\documentclass[10pt]{amsart}

\usepackage[a4paper,hmargin=2.5cm,vmargin=2.5cm]{geometry}
\usepackage{tabularx}
\usepackage{listings}
\usepackage{stmaryrd}
\usepackage{graphicx}
\usepackage{cmap}
\usepackage{amssymb,amsmath,amsthm}
\usepackage{euscript}
\usepackage[normalem]{ulem}
\usepackage{comment}
\usepackage[dvipsnames]{xcolor}
\usepackage{ragged2e}
\usepackage{enumitem}
\usepackage{mathrsfs}
\usepackage[hidelinks,colorlinks=true,linkcolor=purple,citecolor=Cerulean]{hyperref}
\usepackage{tikz-cd}
\usepackage{quiver}
\usepackage{stmaryrd}
\usepackage{multicol}
\usepackage{lineno}
\usepackage{float}
\usepackage{array}
\usepackage{multirow}
\usetikzlibrary{babel}

\DeclareMathOperator{\Ad}{Ad}

\DeclareMathOperator{\ord}{ord}

\DeclareMathOperator{\Spec}{Spec}
\DeclareMathOperator{\Supp}{Supp}
\DeclareMathOperator{\Tot}{Tot}
\DeclareMathOperator{\Proj}{Proj}

\DeclareMathOperator{\Lie}{Lie}
\DeclareMathOperator{\Pic}{Pic}
\DeclareMathOperator{\discrep}{discrep}

\newcommand{\DG}{\text{DG}}
\newcommand{\cO}{\mathcal{O}}
\newcommand{\fg}{\mathfrak g}
\newcommand{\ft}{\mathfrak t}

\renewcommand{\o}{\overline}

\newcommand{\Z}{\mathbb{Z}}

\newcommand{\R}{\mathbb{R}}
\renewcommand{\P}{\mathbb{P}}

\newcommand{\F}{\mathbb{F}}
\newcommand{\G}{\mathbb{G}}

\renewcommand{\O}{\mathbb{O}}

\newcommand{\C}{\mathbb C}
\newcommand{\Q}{\mathbb Q}

\newcommand{\id}{\text{id}}

\newcommand{\Mat}{\text{Mat}}

\newcommand{\Hom}{\text{Hom}}

\newcommand{\codim}{\text{codim}}

\newcommand{\Stab}{\text{Stab}}
\newcommand{\GL}{\text{GL}}

\newcommand{\Sym}{\text{Sym}}

\newcommand{\ad}{{\text{ad}}}
\newcommand{\reg}{{\text{reg}}}

\newcommand{\refl}{\mathrm{refl}}

\newcommand{\Frac}{\text{Frac}}

\newcommand{\rd}{\mathrm{d}}
\newcommand{\red}{\text{red}}

\DeclareMathOperator{\tr}{tr}
\DeclareMathOperator{\rad}{rad}

\DeclareMathOperator{\rk}{rk}
\newcommand{\der}{\text{der}}
\newcommand{\ab}{\text{ab}}
\renewcommand{\ss}{\text{ss}}

\newcommand{\f}{\frac}
\newcommand{\mr}{\leqslant}
\newcommand{\br}{\geqslant}
\renewcommand{\i}{\infty}

\renewcommand{\o}{\overline}
\renewcommand{\sb}{\subseteq}

\newcommand{\ld}{\ldots}
\newcommand{\sm}{\setminus}

\newcommand{\w}{\wedge}
\renewcommand{\t}{\tilde}

\newcommand{\vn}{\varnothing}
\newcommand{\inj}{\hookrightarrow}
\newcommand{\sur}{\twoheadrightarrow}
\newcommand{\op}{\oplus}

\renewcommand{\ld}{\ldots}
\renewcommand{\o}{\overline}

\newcommand{\ot}{\otimes}

\newcommand{\ul}{\uline}

\newcommand{\surj}{\twoheadrightarrow}

\newcommand{\<}{\langle}
\renewcommand{\>}{\rangle}

\renewcommand{\a}{\alpha}
\renewcommand{\b}{\beta}
\newcommand{\e}{\varepsilon}
\renewcommand{\phi}{\varphi}

\newcommand{\Ga}{\Gamma}
\newcommand{\om}{\omega}

\newcommand{\De}{\Delta}
\newcommand{\Om}{\Omega}

\renewcommand{\k}{\Bbbk}
\newcommand{\io}{\iota}

\newcommand{\te}{\theta}

\newcommand{\Th}{\Theta}

\newcommand{\vte}{\vartheta}

\newcommand{\fp}{\mathfrak{p}}

\newcommand{\fh}{\mathfrak{h}}

\newcommand{\fl}{\mathfrak{l}}
\newcommand{\fz}{\mathfrak{z}}

\newcommand{\fR}{\mathfrak{R}}

\newcommand{\fk}{\mathfrak{k}}

\newcommand{\cA}{\mathcal{A}}
\newcommand{\cB}{\mathcal{B}}

\newcommand{\cI}{\mathcal{I}}
\newcommand{\cR}{\mathcal{R}}
\newcommand{\cZ}{\mathcal{Z}}

\newcommand{\cM}{\mathcal{M}}
\newcommand{\cE}{\mathcal{E}}
\newcommand{\cN}{\mathcal{N}}
\newcommand{\cX}{\mathcal{X}}

\newcommand{\cU}{\mathcal{U}}
\newcommand{\cW}{\mathcal{W}}
\newcommand{\cV}{\mathcal{V}}

\newcommand{\tb}[1]{\textbf{#1}}

\newcommand{\iso}{\xrightarrow{
		\,\smash{\raisebox{-0.65ex}{\ensuremath{\scriptstyle\sim}}}\,}}

\theoremstyle{plain}
\newtheorem{lem}{Lemma}[section]
\newtheorem{theo}[lem]{Theorem}
\newtheorem{prop}[lem]{Proposition}
\newtheorem{cor}[lem]{Corollary}

\theoremstyle{definition}
\newtheorem{defi}[lem]{Definition}
\newtheorem{ex}[lem]{Example}
\newtheorem{rem}[lem]{Remark}

\title {Affinizations of Cotangent Bundles of Reductive Group Compactifications}
\author{Nikolay Kononenko}

\begin{document}
	
	\maketitle
	
	\begin{abstract}
		Let $G$ be a connected complex reductive group
		and let $X$ be a smooth projective $G\times G$-equivariant
		compactification of $G$.
		We prove that the algebra $\C[T^\ast X]$ of regular
		functions on the cotangent bundle of $X$ is finitely
		generated and that its spectrum $M$ has symplectic
		singularities in the sense of Beauville.
		Our approach is based on the geometry of logarithmic
		cotangent bundles and the construction of a suitable
		relative log canonical model.
		As a consequence, the projectivized tangent bundle
		$\P(T_X)$ is of Fano type.
		
		Furthermore, we establish a semismall estimate for the
		fibers of the moment map of any Hamiltonian
		$G\times G$-variety $\cM$ with symplectic singularities
		that is birationally isomorphic to $T^\ast G$ as a
		Hamiltonian variety. Namely, for every $\xi$ in the
		image of the moment map $\mu$, we have
		\[
		2\dim\mu^{-1}(\xi)+\dim\O_\xi \mr \dim\cM,
		\]
		where $\O_\xi$ denotes the coadjoint orbit through $\xi$.
		In particular, this estimate holds for $M$.
		The key ingredient of the proof is an isotropy property
		of moment-map fibers, established using reflexive
		differential forms and an explicit computation over
		a discrete valuation ring.
	\end{abstract}

	
	\section{Introduction} \label{/intr/}
	
	\subsection{Background of the question} The study of the algebra of symmetric tensors
	\[
	S(X)=\bigoplus_{m\geq 0}
	H^0(X,\Sym^m(T_X))
	=\C[T^\ast X]
	\]
	of a smooth projective variety has recently received
	considerable attention, see \cite{bl26,fl25}.
	In particular, Fu and Liu \cite[Question~1.1]{fl26}
	ask when this algebra is finitely generated and what
	singularities its spectrum possesses. For smooth projective toric varieties and smooth
	projective horospherical varieties with small boundary,
	strong results concerning these questions were obtained
	in \cite{fl25}. 
	
	In the present paper, we address these
	questions for another natural class of spherical varieties,
	namely equivariant compactifications of connected
	reductive groups. Our approach is based on the geometry of the logarithmic
	cotangent bundle and the relative minimal model program. 
	
	In particular, we prove that the cotangent affinizations
	of these compactifications are symplectic orbifold cones
	in the sense of \cite{fl25}. This extends the known class of projective manifolds
	to which the Fano-type criterion of
	\cite[Theorem~1.3]{fl25} applies.
	
	\subsection{Geometric representation theory motivation} 
	
	The original motivation for the present work comes from
	geometric representation theory, more specifically, from
	the study of Coulomb branches and $S$-duality for Hamiltonian
	varieties (see \cite{nak24} for a survey).
	In this framework, Coulomb branches associated with
	symplectic representations are expected to arise as
	Kostant--Whittaker reductions of the corresponding
	$S$-dual Hamiltonian varieties; see
	\cite[\S1.7.3, (1.7.2)]{bdfrt25}
	and the general framework of relative Langlands duality
	developed in \cite{bzsv24}.
	This motivates the study of affine Hamiltonian varieties
	before performing the corresponding Whittaker reductions.
	
	In the orthosymplectic setting, the expected description of
	Coulomb branches in terms of orthosymplectic bow varieties
	(see Nakajima's lectures \cite{nak23a,nak23b} reporting on
	joint work with Hanany and Finkelberg) motivates the study of
	normalizations of closures of certain nilpotent orbits as
	elementary Hamiltonian building blocks.
	Some of these normalizations can be realized as affinizations
	of cotangent bundles of generalized flag varieties via
	birational Springer morphisms. Of particular interest to us is the
	observation that some of these partial flag varieties are themselves
	equivariant compactifications of reductive algebraic groups.
	For instance, a connected component of the Grassmannian of maximal
	isotropic subspaces in a $2n$-dimensional quadratic space is an
	$\operatorname{SO}(n)\times\operatorname{SO}(n)$-equivariant
	compactification of $\operatorname{SO}(n)$, $n \br 3$. 
	See~\S\ref{/intr/ex/} for more examples related to classical groups.
	
	An exceptional analogue of this picture arises in type $G_2$.
	In separate work in preparation, the author has obtained
	a description of the Coulomb branch associated with the
	seven-dimensional fundamental representation of $G_2$
	as a Kostant--Whittaker reduction of the affinization
	of the cotangent bundle of the double Cayley Grassmannian
	$\DG$. This description, which is not used in the proofs
	below, was the starting point of the present investigation.
	
	\subsubsection{Symplectic singularities} One of the fundamental geometric 
	properties of Coulomb branches is that they are expected to have symplectic singularities in the
	sense of Beauville \cite{bea00}. In the case of Coulomb branches
	of cotangent type, this was conjectured by
	Braverman-Finkelberg-Nakajima and subsequently established
	by Bellamy \cite[Theorem 1.1]{bel23}.
	The analogous expectation in the noncotangent setting is
	formulated in \cite[\S 1.2]{bdfrt25}.
	In view of the above relationship between Coulomb branches
	and cotangent affinizations via Kostant-Whittaker reduction,
	it is natural to expect that the affine Hamiltonian varieties
	from which Coulomb branches are obtained already possess
	symplectic singularities.
	
	It is worth noting that the normalizations of nilpotent orbit
	closures, which appear as building blocks in the orthosymplectic
	setting, are classical examples of varieties with symplectic
	singularities (see \cite[\S 2.5]{bea00}).
	Together with the aforementioned results and conjectures on
	the singularities of Coulomb branches, this provides further
	motivation for the expectation that cotangent affinizations
	of equivariant group compactifications possess symplectic
	singularities.
	
	\subsubsection{Semismall estimate} Another important property in this context is the \emph{semismall
	estimate} for the fibers of the moment map. Namely, for a
	Hamiltonian $H$-variety $\cM$ with moment map
	$\mu\colon \cM\to\mathfrak{h}^\ast$, one considers the inequality $2\dim\mu^{-1}(\xi)+\dim(H\cdot\xi)
	\mr \dim \cM$ for every $\xi\in\mathfrak{h}^\ast$ with nonempty fiber. See \S\ref{/intr/main/} 
	for a more detailed discussion of this notion.
	
	The importance of such estimates from the representation-theoretic
	point of view becomes particularly apparent in the
	Moore--Tachikawa formalism \cite{mt12}, where more complicated
	Hamiltonian varieties are constructed from elementary building
	blocks by successive Hamiltonian reductions.
	The semismall estimate allows one to control the dimensions
	of the fiber products arising in these constructions.
	An illustration of this approach is provided by the work
	of Nakajima and Takayama on Cherkis bow varieties.
	See \cite[Prop.~3.10, Cor.~3.11]{nt17} for related dimension
	estimates, and especially \cite[\S E.3, (E.1)]{nt17},
	where an estimate of the above form appears explicitly.
	
	Furthermore, the semismall estimate for the cotangent
	affinization of the double Cayley Grassmannian plays a crucial
	role in the author's aforementioned results concerning the
	Coulomb branch associated with the seven-dimensional fundamental
	representation of $G_2$.
	It is therefore natural to ask whether this estimate is a
	general feature of cotangent affinizations of equivariant
	reductive group compactifications, rather than a peculiarity of the
	classical or exceptional examples considered above.
	The results of the present paper provide a uniform affirmative
	answer to these questions for smooth projective equivariant
	compactifications of reductive groups.
	
	\subsection{Main results} \label{/intr/main/} Let \(G\) be a connected complex reductive group over $\C$. Let \(X\) be a smooth projective
	\(G \times G\)-equivariant compactification of \(G\), with open-orbit action
	\((a,b)u=aub^{-1}\), $a, b \in G$, $u \in G \sb X$. Set
	\[
	R=\Gamma(T^\ast X,\cO_{T^\ast X}),\qquad M=\Spec R .
	\]
	Equivalently, $M$ is the \emph{affinization} of $T^\ast X$. There is a natural \emph{affinization
	morphism} \(\alpha \colon T^\ast X \to M\).
	
	\begin{theo} \label{/intr/thm:main}
		\(R\) is a finitely generated normal \(\C\)-algebra, the affinization
		morphism \(\a\) is birational, and there exists an effective \(\Q\)-divisor \(\De_M\) such that \((M, \De_M)\) is a Kawamata log terminal pair.
	\end{theo}
	
	For the definition of a Kawamata log terminal (klt) pair, see \cite[\S2.3, Def.~2.34]{km98}. Also see the discussion before Lemma \ref{/klt/klt/klt} below. The proof of Theorem \ref{/intr/thm:main} occupies the whole \S\ref{/klt/}. See in \S\ref{/intr/str/} for more details about the strategy of the proof.
	
	\begin{rem} \label{/intr/rem_bir}
		The birationality of the affinization morphism $\alpha$ follows from known results. Indeed, since $X$ is
		a smooth projective spherical variety admitting a $G\times G$-stable affine open subset, its tangent
		bundle $T_X$ is big by \cite[Prop.~3.10]{liu23}. On the other hand, by \cite[Theorem~1.3(1.3.1)]{fl25},
		the affinization morphism of the cotangent bundle of a smooth projective variety is birational if and
		only if its tangent bundle is big. Our argument given in \S\ref{/klt/bir/} provides a more direct proof of birationality, which does not require passing through the bigness of $T_X$.
	\end{rem}
	
	\begin{rem}
		The logarithmic analogue of the algebra considered here
		is well understood. Indeed, let $W$ be a smooth projective
		log homogeneous equivariant compactification of $G$
		with boundary $D$. By
		\cite[Examples~2.3.4 and~3.1.7]{bri09}, one has
		\(
		H^0\bigl(W,\operatorname{Sym}^{\bullet}
		T_W(-\log D)\bigr)
		\simeq
		\operatorname{Sym}(\mathfrak g)
		\otimes_{\operatorname{Sym}(\mathfrak g)^G}
		\operatorname{Sym}(\mathfrak g).
		\)
		In particular, the logarithmic symmetric tensor algebra
		is finitely generated, and its spectrum has dimension
		$2\dim G-\operatorname{rk}G$.
		
		Passing to the ordinary tangent bundle presents an
		additional difficulty. Indeed, the algebra of ordinary
		symmetric tensors has transcendence degree $2\dim G$
		by the birationality of the affinization morphism.
		One of the main ingredients of our approach is a
		birational modification of the logarithmic cotangent
		bundle which allows us to recover the ordinary
		symmetric tensor algebra as the coordinate ring of
		an affine open subset of a relative log canonical model.
	\end{rem}
	
	\begin{theo} \label{/intr/thm:symp_sing}
		The variety $M$ has symplectic singularities. 
	\end{theo}
	
	For the definition of symplectic singularities, see \cite[Def.~1.1]{bea00}. The proof of Theorem \ref{/intr/thm:symp_sing} is given in \S\ref{/symp/symp_sing/}. The next corollary follows immediately from \cite[Prop.~1.3]{bea00}:
	
	\begin{cor} \label{/intr/cor:gor}
		The variety $M$ has rational Gorenstein singularities.
		In particular, it is Cohen--Macaulay.
	\end{cor}
	
	Recall that a normal projective variety $Y$ is said to be
	of \emph{Fano type} if there exists an effective
	$\mathbb{Q}$-divisor $\Delta$ on $Y$ such that the pair
	$(Y,\Delta)$ is klt and $-(K_Y+\Delta)$ is ample, see e.g.~\cite[\S1.2]{fl25}.  
	From the point of view of birational geometry, the next corollary
	extend the class of projective manifolds whose projectivized
	tangent bundles are known to be of Fano type, complementing
	the results of Fu and Liu \cite[Cor.~1.5 and Theorem 1.6]{fl25}. 
	For a vector bundle $\cE$ on a variety, we use the
	Grothendieck convention for $\P(\cE)$. For a vector
	space $W$, when describing a projective homogeneous
	space in terms of incidence conditions, $\P(W)$
	denotes the space of one-dimensional subspaces of $W$.
	
	\begin{cor} \label{/intr/cor:fano}
		The variety $\P(T_X)$ is of Fano type. In particular, $X$ is of Fano type. 
	\end{cor}
	
	\begin{proof}
		By Theorem~\ref{/intr/thm:main}, the affinization
		morphism $\a$ is birational. By
		Theorem~\ref{/intr/thm:symp_sing}, the variety $M$
		has symplectic singularities, with symplectic form
		$\om_M$ on $M_\reg$ induced by the canonical symplectic
		form on $T^\ast X$.
		On the dense open subset over which $\a$ is an
		isomorphism, the Poisson bracket associated with
		$\om_M$ coincides with the bracket on $M$ induced by
		the canonical Poisson bracket on $T^\ast X$.
		The two brackets therefore coincide everywhere on
		$M_\reg$.
		Consequently, $M$ is a symplectic orbifold cone in
		the sense of \cite[Def.~1.1]{fl25}. Both assertions
		follow from \cite[Theorem~1.3(1.3.2)]{fl25}.
	\end{proof}
	
	\begin{rem}
		The assertion that $X$ itself is of Fano type is
		already known, since every $\Q$-factorial projective
		spherical variety is of Fano type
		(see \cite[Remark~5.3]{fl25} and the reference therein).
		The additional assertion here concerns the
		projectivized tangent bundle $\P(T_X)$.
	\end{rem}
	
	Before we formulate the next result, we need to introduce some terminology. Let $\cM$ be an irreducible Poisson algebraic variety equipped with Hamiltonian action of linear algebraic group $H$ with Lie algebra $\fh$, see \cite[\S3, Def.~3.1.1]{los09} or \cite[\S1.4]{cg97} in the smooth setting. Let $\mu \colon \cM \to \fh^\ast$ be the moment map. For $\xi \in \fh^\ast$, denote by $\O_\xi$ the coadjoint $H$-orbit passing through $\xi$.
	
	\begin{defi}
		We say that a Hamiltonian $H$-variety $\cM$
		satisfies the \emph{semismall estimate} if, for every
		$\xi\in\fh^\ast(\C)$ such that $\mu^{-1}(\xi)\ne\vn$,
		one has \(2\dim\mu^{-1}(\xi)+\dim\O_\xi\mr\dim\cM\).
	\end{defi}
	
	The terminology is motivated by the usual notion of
	semismallness of a morphism, see
	\cite[Prop.~4.2.1(3), Def.~4.2.2]{dcm09}.
	Our inequality is the analogous dimension estimate with
	respect to the decomposition of $\fh^\ast$ into coadjoint
	$H$-orbits. Since this decomposition generally consists of infinitely
	many orbits, it need not constitute a stratification in
	the usual sense employed in the theory of semismall morphisms.
	
	\begin{defi}
		Let $H$ be a connected algebraic group and let $X$ and $X'$ be irreducible Hamiltonian $H$-varieties.
		We say that $X$ and $X'$ are \emph{birationally isomorphic as Hamiltonian $H$-varieties} if there exist nonempty $H$-stable open subsets $U \sb X$ and $U' \sb X'$ and an isomorphism \(\phi \colon U \to U'\) of Hamiltonian $H$-varieties, that is, an $H$-equivariant Poisson isomorphism satisfying
		$\mu_{X'} \circ \phi = \mu_X|_U$.
	\end{defi}
	
	Since $X$ is smooth and equipped with a regular
	$G\times G$-action, its cotangent bundle $T^\ast X$
	is naturally a Hamiltonian $G\times G$-variety,
	see \cite[Prop.~1.4.8]{cg97}.
	The canonical Poisson bracket on $T^\ast X$ induces
	a Poisson bracket on $R=\C[T^\ast X]$, and hence a
	Poisson structure on $M=\Spec R$. Since $G\times G$ is affine, the action morphism on
	$T^\ast X$ induces a coaction \(R\longrightarrow \C[G\times G]\otimes_{\C} R\).
	Here we use the natural identification $\C[(G\times G)\times T^\ast X] 
	=\C[G\times G]\otimes_{\C}R$, which follows, for instance, from flat base change
	for global sections. Thus the $G\times G$-action descends to a regular
	action on $M$. Since the target of the moment map is affine, the
	moment map on $T^\ast X$ also factors through $M$.
	The Hamiltonian identities descend to $R$, making
	$M$ a Hamiltonian $G\times G$-variety.
	
	It follows from the proof of birationality in
	Theorem~\ref{/intr/thm:main}, given in
	\S\ref{/klt/bir/}, that there exists a nonzero
	$s\in R$ such that \(\a_s\colon (T^\ast G)_s
	=(T^\ast X)_s\longrightarrow M_s\) is an isomorphism.
	Set $H=G\times G$ and \(M^\circ=\bigcup_{h\in H(\C)}hM_s\). 
	By equivariance, \(\a^{-1}(hM_s)=h(T^\ast X)_s
	\subset T^\ast G\) for every $h\in H$, and the restriction of $\a$
	over $hM_s$ is an isomorphism. These isomorphisms glue, since they are restrictions
	of the same morphism $\a$. Hence \(\a^{-1}(M^\circ)\iso M^\circ\)
	is an equivariant isomorphism of dense $H$-stable open
	subsets. It is compatible with the Poisson structures
	and the moment maps. Consequently, $M$ and $T^\ast G$ are birationally
	isomorphic as Hamiltonian $G\times G$-varieties.

	\begin{theo} \label{/intr/theo:ss}
		Let $\cM$ be an irreducible variety with symplectic
		singularities, endowed with the associated Poisson
		structure. Suppose that $\cM$ is a Hamiltonian $G\times G$-variety
		birationally isomorphic to $T^\ast G$ as a
		Hamiltonian $G\times G$-variety.
		Then $\cM$ satisfies the semismall estimate.
	\end{theo}
	
	\begin{cor} \label{/intr/cor:ss}
		$M$ satisfies the semismall estimate.
	\end{cor}
	
	\begin{rem}\label{/intr/rem_leaf}
		The proof of Theorem~\ref{/intr/theo:ss} yields
		a stronger, leafwise estimate.
		Namely, let $Z$ be an irreducible component of
		$\mu^{-1}(\xi)_\red$ and let $S'$ be the unique
		symplectic leaf such that $Z\cap S'$ is dense
		and open in $Z$.
		Then the smooth locus of the reduced variety
		$Z\cap S'$ is isotropic in $S'$
		(see Proposition~\ref{/symp/isotr/main}), and
		\(
		2\dim Z+\dim\O_\xi\mr\dim S'.
		\)
	\end{rem}
	
	\begin{rem} \label{/intr/rem-los}
		Theorem~\ref{/intr/theo:ss} is related to
		\cite[Conj.~6.4]{los09fib}, formulated by Losev
		for irreducible affine Hamiltonian varieties in the
		smooth symplectic setting. The conjectured inequality is
		\(2\dim\mu^{-1}(\xi)+\dim\O_\xi
		\mr
		2\dim\cM-m_H(\cM)-\operatorname{def}_H(\cM)\).
		Here $m_H(\cM)$ denotes the maximal dimension of an
		$H$-orbit in $\cM$, and \(\operatorname{def}_H(\cM)
		=m_H(\cM)-m_H(\operatorname{Im}\mu)\) is the defect of the 
		Hamiltonian action. Since these invariants are determined by 
		the dimensions of general orbits, they are invariant under birational
		isomorphisms of Hamiltonian varieties.
		
		Under the left trivialization $T^\ast G\cong G\times\fg$,
		the $G\times G$-action is given by \((a,b)\cdot(u,x)=(aub^{-1},\Ad_b x)\).
		Consequently, \(\Stab_{G\times G}(u,x)
		=\{(ubu^{-1},b):b\in Z_G(x)\}\). The moment map is given, under 
		the signed identification of $(\fg\op\fg)^\ast$ with $\fg\op\fg$, by
		\(\mu(u,x)=(\Ad_u x,x)\). For regular semisimple $x$, the stabilizers of
		$(u,x)$ and $\mu(u,x)$ have dimensions $\rk G$
		and $2\rk G$, respectively. Hence \(m_H(\cM)=2\dim G-\rk G\), \(\operatorname{def}_H(\cM)=\rk G\).
		In particular, \(m_H(\cM)+\operatorname{def}_H(\cM)
		=\dim\cM\), that is, the Hamiltonian action is coisotropic
		in the sense of \cite[\S2.1]{los09fib}.
		
		Thus Theorem~\ref{/intr/theo:ss} establishes Losev's
		inequality for smooth Hamiltonian varieties in the
		Hamiltonian birational class of $T^\ast G$ and extends
		it, within this birational class, to varieties with
		symplectic singularities and to non-affine varieties.
	\end{rem}
	
	\begin{rem}
		The relation between isotropy of moment-map fibers
		and the above dimension estimate also appears in
		\cite[Proposition~2.1.1]{fgt25}, in the context of
		smooth affine Hamiltonian varieties and the study of
		Lagrangian subvarieties of hyperspherical varieties.
		In particular, coisotropicity implies the
		corresponding isotropy property for general
		moment-map fibers.
		The main additional difficulty in our setting is to
		establish the leafwise isotropy property of
		Remark~\ref{/intr/rem_leaf} for every irreducible
		component of every moment-map fiber, including
		components contained in the singular locus of
		the ambient variety.
		We achieve this by studying the specialization of
		the Liouville form along divisorial valuations and
		using the functoriality of pull-backs of reflexive
		differential forms.
	\end{rem}
	
	\subsection{Some examples for classical groups} \label{/intr/ex/}
	
	We discuss several examples of smooth projective equivariant
	compactifications of reductive groups for which the
	affinization of the cotangent bundle admits an explicit
	description and the conclusions of our main theorem are
	already known.
	
	Suppose that an equivariant compactification $X$ of a
	reductive group $G$ is homogeneous under a larger semisimple
	group $S$, i.e., $X \cong S/P$ for some parabolic subgroup
	$P \subset S$. The moment map \(\mu \colon T^\ast X \longrightarrow \mathfrak s^\ast\) 
	is the generalized Springer map associated with $P$.
	It is projective and generically finite onto the closure
	$\overline{\cO_P}$ of the Richardson nilpotent orbit
	associated with $P$ (see \cite{rich74} and
	\cite[Introduction]{nam08}). Since $\mu$ is projective and its image
	$\overline{\cO_P}$ is affine, the intermediate
	variety in its Stein factorization is $M=\Spec\Ga(T^\ast X,\cO_{T^\ast X})$.
	The morphism $M\to\overline{\cO_P}$ is finite.
	Moreover, $M$ is normal since $T^\ast X$ is normal,
	and the generic finiteness of $\mu$ implies that
	$T^\ast X\to M$ is birational. Consequently, $M$ is the normalization of
	$\overline{\cO_P}$ in the function field
	$\C(T^\ast X)$. Over the regular locus of $M$, the canonical
	symplectic form on $T^\ast X$ descends to a regular
	symplectic form; see also the general argument in
	\S\ref{/symp/form/}. Thus the projective birational
	affinization morphism is a symplectic resolution
	of $M$. So in this case, the finite
	generation of $\C[T^\ast X]$ and the symplectic singularity
	property of $\Spec \C[T^\ast X]$ follow from the classical
	theory of Springer maps. 
	
	We discuss several examples in which the Springer map is
	birational and the corresponding nilpotent orbit closure
	is normal. In these cases, the affinization of $T^\ast X$
	is isomorphic to the nilpotent orbit closure itself.
	
	\begin{ex}\label{ex:gl-projective}
		The group $\mathrm{GL}(n)$ admits a smooth projective
		equivariant compactification
		\(X=\mathbb P(\operatorname{Mat}_n\oplus\mathbb C)
		\cong\mathbb P^{n^2}\)
		via the embedding $g\mapsto[g:1]$. Here the action of
		$\mathrm{GL}(n)\times\mathrm{GL}(n)$ is given by
		\((a,b)\cdot[A:t]=[aAb^{-1}:t]\).
		The image of the embedding is the open subset defined by
		$t\ne 0$ and $\det A\ne 0$.
		Recall that, for a finite-dimensional vector space $W$,
		\(T^\ast\mathbb P(W)\cong
		\{(L,A)\in\mathbb P(W)\times\mathfrak{sl}(W)
		\mid \operatorname{im}A\subseteq L\subseteq\ker A\}\).
		The Springer map is given by the projection
		$(L,A)\mapsto A$. Its image is the closure of the minimal
		nonzero nilpotent orbit in $\mathfrak{sl}(W)$, and it is
		birational onto its image, since $L=\operatorname{im}A$
		whenever $A\ne 0$.
		By the normality of nilpotent orbit closures in type $A$
		\cite{kp79}, the affinization of $T^*X$ is isomorphic to
		\(\overline{\mathcal O_{(2,1^{n^2-1})}}
		\subseteq\mathfrak{sl}_{n^2+1}\).
	\end{ex}
	
	\begin{ex}
		The group $\mathrm{GL}(n)$ also admits a smooth projective
		equivariant compactification $X=\operatorname{Gr}(n,2n)$
		via the graph embedding \(g\longmapsto
		\Gamma_g=\{(gv,v)\mid v\in\mathbb C^n\}\).
		Its image consists of the $n$-dimensional subspaces of
		$\mathbb C^n\oplus\mathbb C^n$ for which both coordinate
		projections are isomorphisms. This is an open subset,
		and the two-sided action of
		$\mathrm{GL}(n)\times\mathrm{GL}(n)$ corresponds to the
		natural action on the two summands.
		Recall that
		\(
		T^\ast\operatorname{Gr}(k,N) \cong
		\{(L,A)\in\operatorname{Gr}(k,N)\times\mathfrak{sl}_N
		\mid \operatorname{im}A\subseteq L\subseteq\ker A\}.
		\)
		For $k=n$ and $N=2n$, the image of the Springer map is
		\(
		\overline{\mathcal O_{(2^n)}}
		=\{A\in\mathfrak{sl}_{2n}\mid A^2=0\}.
		\)
		The Springer map is birational onto its image, since
		$L=\operatorname{im}A=\ker A$ whenever
		$\operatorname{rk}A=n$. By \cite{kp79}, this orbit closure
		is normal and hence is isomorphic to the affinization
		of $T^*X$.
	\end{ex}
	
	\begin{ex}
		The group $\mathrm{SL}(2)$ admits a smooth projective
		equivariant compactification given by the three-dimensional
		quadric
		\(
		X=Q^3=
		\{[A:t]\in\mathbb P(\operatorname{Mat}_2\oplus\mathbb C)
		\mid \det A=t^2\},
		\)
		via the embedding $g\mapsto[g:1]$. 
		Let $V$ be a five-dimensional nondegenerate quadratic
		space. Identify $Q^3$ with the orthogonal Grassmannian
		$\operatorname{OGr}(1,V)$. Then
		\(
		T^\ast Q^3\simeq
		\{(L,A)\in Q^3\times\mathfrak{so}(V)
		\mid A(L)=0,\ A(L^\perp)\subseteq L\}.
		\)
		Since $A$ is skew-adjoint, the incidence conditions imply
		\(
		A(V)\subseteq L^\perp,
		A(L^\perp)\subseteq L, A(L)=0.
		\)
		Hence $A^3=0$. Moreover, since $L$ is one-dimensional
		and $L^\perp$ has codimension one in $V$, we have
		$\operatorname{rk}A \mr 2$.		
		Choose a Witt decomposition $V=L\oplus W_0\oplus L'$,
		with generators $e\in L$ and $f\in L'$ satisfying
		$(e,f)=1$. Note that $W_0 = (L \op L')^\bot$. 
		For any $v\in W_0$, the endomorphism defined by
		\(
		A(e)=0,
		A(f)=v\),
		\(A(w)=-(v,w)e\), $w\in W_0$,
		belongs to $\mathfrak{so}(V)$ and satisfies the above
		incidence conditions. If $(v,v)\ne 0$, then
		\(
		A^2(f)=-(v,v)e\ne 0.
		\)
		Consequently, a general element of the image of the
		Springer map has
		\(
		\operatorname{rk}A=2,
		\operatorname{rk}A^2=1, A^3=0.
		\)
		Its Jordan type is therefore $(3,1,1)$. Moreover, the
		Springer map is birational, since $L=\operatorname{im}A^2$
		on this dense open subset.		
		The unique minimal degeneration of $(3,1,1)$ is
		$(2,2,1)$. Deleting the common first column
		reduces this degeneration to $(2)\rightsquigarrow(1,1)$
		in $\mathfrak{sp}_2$, which is of type $a$ in the
		terminology of \cite[\S\S3.3--3.4, Table~I]{kp82}. Hence the orbit closure
		$\overline{\mathcal O_{(3,1,1)}}$ is normal by
		\cite[Theorem 16.2(ii)]{kp82}.		
		Thus the affinization of $T^*Q^3$ is isomorphic to
		$\overline{\mathcal O_{(3,1,1)}}\subseteq\mathfrak{so}_5$.
	\end{ex}
	
	\begin{ex}
		For $n\geq 2$, the group $\mathrm{PGL}(n)$ admits a
		smooth projective equivariant compactification
		\(
		X=\mathbb P(\operatorname{Mat}_n)
		\cong \mathbb P^{n^2-1}
		\)
		via the embedding $[g]\mapsto[g]$.
		Arguing as in Example~\ref{ex:gl-projective}, we conclude
		that the affinization of $T^\ast X$ is isomorphic to the
		closure of the minimal nonzero nilpotent orbit
		\(
		\overline{\mathcal O_{(2,1^{n^2-2})}}
		\subseteq\mathfrak{sl}_{n^2}.
		\)
	\end{ex}
	
	\begin{ex}\label{ex:so-even}
		Let $V$ be a $2n$-dimensional nondegenerate quadratic
		space. The group $\mathrm{SO}(V)$ admits a smooth
		projective equivariant compactification
		\(
		X=\operatorname{OGr}^+(2n,V\oplus V)
		\cong \operatorname{OGr}^+(2n,4n),
		\)
		where $V\oplus V$ is equipped with the quadratic form
		$q_V\oplus(-q_V)$ and the superscript $+$ denotes the
		connected component containing the diagonal.
		The embedding is given by $g\mapsto\Gamma_g$. Indeed,
		the maximal isotropic subspaces for which both coordinate
		projections are isomorphisms are precisely the graphs of
		isometries of $V$. The connected component containing
		the diagonal selects the graphs of determinant-one
		isometries.
		
		The cotangent bundle admits the description
		\(
		T^\ast X\cong
		\{(L,A)\in X\times\mathfrak{so}_{4n}
		\mid \operatorname{im}A\subseteq L\subseteq\ker A\}.
		\)
		For a fixed maximal isotropic subspace $L$, the
		corresponding endomorphisms form a vector space
		canonically isomorphic to $\bigwedge^2 L$. Since
		$\dim L=2n$ is even, a general such endomorphism has
		rank $2n$. Hence a general element of the image of the
		Springer map has Jordan type $(2^{2n})$.
		This very even partition determines two distinct
		nilpotent $\mathrm{SO}(4n)$-orbits
		\cite[Theorem 5.1.4]{cm93}. We denote by
		$\mathcal O^+_{(2^{2n})}$ the orbit consisting of those
		endomorphisms of Jordan type $(2^{2n})$ whose images
		belong to the chosen connected component $X$.
		The Springer map is birational onto
		$\overline{\mathcal O^+_{(2^{2n})}}$, since
		$L=\operatorname{im}A=\ker A$ whenever
		$\operatorname{rk}A=2n$. By
		\cite[Theorem 17.3(b)]{kp82}, this orbit closure is normal
		and hence is isomorphic to the affinization of $T^*X$.
	\end{ex}
	
	\begin{ex}
		Let $V$ be a $2n$-dimensional symplectic vector space.
		The graph embedding realizes $\mathrm{Sp}(V)$ as an open
		orbit in the Lagrangian Grassmannian
		\(
		X=\operatorname{LGr}(2n,V\oplus V)
		\cong \operatorname{LGr}(2n,4n),
		\)
		where $V\oplus V$ is equipped with the symplectic form
		$\omega_V\oplus(-\omega_V)$. As in Example~\ref{ex:so-even}, we have
		\(
		T^\ast X \cong
		\{(L,A)\in X\times\mathfrak{sp}_{4n}
		\mid \operatorname{im}A\subseteq L\subseteq\ker A\}.
		\)
		For a fixed Lagrangian subspace $L$, the corresponding
		endomorphisms form a vector space canonically isomorphic
		to $\operatorname{Sym}^2 L$. Consequently, a general
		element of the image of the Springer map has rank $2n$
		and Jordan type $(2^{2n})$. The Springer map is birational, since
		$L=\operatorname{im}A=\ker A$ on this dense open subset.
		By \cite[Proposition 18.2]{kp82}, the orbit closure
		$\overline{\mathcal O_{(2^{2n})}}$ has rational
		singularities and, in particular, is normal. Thus the
		affinization of $T^*X$ is isomorphic to
		\(
		\overline{\mathcal O_{(2^{2n})}}
		\subseteq\mathfrak{sp}_{4n}.
		\)
	\end{ex}
	
	\begin{ex}
		Let $V$ be a $(2n+1)$-dimensional nondegenerate quadratic
		space. As in Example~\ref{ex:so-even}, the graph
		embedding realizes $\mathrm{SO}(V)$ as an open orbit in
		the spinor variety
		\(
		X=\operatorname{OGr}^+(2n+1,V\oplus V)
		\cong \operatorname{OGr}^+(2n+1,4n+2),
		\)
		where $V\oplus V$ is equipped with the quadratic form
		$q_V\oplus(-q_V)$ and the connected component containing
		the diagonal is chosen. Since a general alternating form on a
		$(2n+1)$-dimensional vector space has rank $2n$, a
		general element $A$ of the image of the Springer map
		satisfies
		\(
		A^2=0, \operatorname{rk}A=2n.
		\)
		The corresponding Richardson orbit is therefore
		$\mathcal O_{(2^{2n},1^2)}$.
		
		To establish birationality, let $A$ belong to this orbit
		and set $I=\operatorname{im}A$. Since $A$ is
		skew-adjoint, we have $\ker A=I^\perp$. The fiber of the
		Springer map over $A$ consists of maximal isotropic
		subspaces $L$ belonging to $X$ and satisfying
		\(
		I\subseteq L\subseteq I^\perp.
		\)
		The quotient $I^\perp/I$ is a nondegenerate
		two-dimensional quadratic space, which has exactly two
		isotropic lines. The corresponding maximal isotropic
		subspaces of $V\oplus V$ belong to different connected
		components of the maximal orthogonal Grassmannian. 
		Thus exactly one of these subspaces belongs to $X$.
		It follows that the Springer map is birational.
		
		By \cite[Proposition 18.2]{kp82}, the orbit closure
		$\overline{\mathcal O_{(2^{2n},1^2)}}$ has rational
		singularities and hence is normal. Consequently, the
		affinization of $T^\ast X$ is isomorphic to
		\(
		\overline{\mathcal O_{(2^{2n},1^2)}}
		\subseteq\mathfrak{so}_{4n+2}.
		\)
	\end{ex}
	
	Recall that the normalization of a nilpotent orbit closure
	in a complex semisimple Lie algebra has symplectic
	singularities (see \cite[\S2.5]{bea00}).
	Thus the assertion of Theorem~\ref{/intr/thm:symp_sing}
	is already known in all the above examples.
	
	Moreover, the semismall estimate for the moment map
	on \(T^\ast X\) follows from Vinberg's theorem on
	the modality of Borel subgroup actions
	(see Remark~\ref{/intr/rem-los} and the discussion following \cite[Conjecture~6.4]{los09fib}). 
	Note that, since $T^\ast X$ is Hamiltonian birational to
	$T^\ast G$, the computation in
	Remark~\ref{/intr/rem-los} gives \(m_{G\times G}(T^\ast X)
	+\operatorname{def}_{G\times G}(T^\ast X)
	=\dim T^\ast X\). In the above examples, the affinization morphism
	\(T^\ast X\to M\) is projective and surjective.
	Consequently, the semismall estimate for the moment
	map on \(T^\ast X\) implies the corresponding estimate
	for the moment map on \(M\).
	Thus the assertion of Corollary~\ref{/intr/cor:ss}
	also follows from known results in these examples.
	
	\begin{rem} \label{/intr/rem-not-surj}
		In all the above examples, the affinization morphism $\a \colon T^\ast X \longrightarrow
		M$ is projective and, in particular, surjective. 
		However, this is not the case for arbitrary smooth
		projective equivariant compactifications of
		semisimple groups, even if the boundary is
		irreducible. Namely, in separate work, the author has established that
		the affinization morphism for the double Cayley
		Grassmannian $\DG$ is not surjective.
		The proof of this assertion is not included here.
		Since the affinization morphism is dominant, its
		non-surjectivity implies that it is not proper.
		Thus, although the affinization of the cotangent
		bundle has symplectic singularities, the affinization
		morphism itself need not be a symplectic resolution.
	\end{rem}
	
	\subsection{Structure of the paper and strategy of the proofs} \label{/intr/str/}
	
	The paper consists of two main parts.
	In \S\ref{/klt/}, we study the affinization $M$ using
	methods of birational geometry and prove
	Theorem~\ref{/intr/thm:main}.
	In \S\ref{/symp/}, we establish that $M$ has symplectic
	singularities and prove the semismall estimate in the
	more general Hamiltonian setting of
	Theorem~\ref{/intr/theo:ss}.
	
	\subsubsection{Birational geometry}
	
	The main idea of the proof of Theorem~\ref{/intr/thm:main}
	is to realize $M$ as an affine open subset of a relative
	log canonical model. To this end, we construct a smooth
	variety $V$, projective over a normal affine variety $S$,
	and a reduced simple normal crossings divisor $B$ such that
	\(K_V+B\sim 0\) and
	\(R\cong\Gamma(V\setminus\Supp B,\cO_V)\).
	We then perturb the log Calabi--Yau pair $(V,B)$ to obtain
	a klt pair whose log canonical divisor is big over $S$,
	and apply the results of Birkar, Cascini, Hacon and
	McKernan \cite[Theorem~1.2]{bchm10}.
	
	The construction of $V$ relies on the geometry of the
	wonderful compactification and logarithmic cotangent
	bundles.
	In \S\ref{/klt/red-ss-tor/} and \S\ref{/klt/wond/},
	using the central isogeny $G\to G_\ad\times G_\ab$,
	we introduce an auxiliary compactification
	$Q=Q_\ss\times Q_\ab$ of $G_\ad\times G_\ab$.
	Here $Q_\ss$ is the wonderful compactification of $G_\ad$
	and $Q_\ab$ is a smooth projective toric compactification
	of $G_\ab$.
	The logarithmic cotangent bundle of $Q$ is equipped
	with a projective compactified moment map onto the
	normal affine variety
	\(S=\fg\times_{\fg\sslash G}\fg\).
	
	A key ingredient, established in \S\ref{/klt/bir/}
	using Liu's results, is that the restriction of the
	ordinary cotangent bundle of a smooth projective
	equivariant compactification of $G$ to any boundary
	divisor has moment-map image of dimension strictly
	smaller than $\dim S$
	(Lemma~\ref{/klt/bir/im}).
	This has two applications in the proof.
	First, it allows us to construct a dense affine
	principal open subset of $T^\ast X$ contained in
	$T^\ast G$, thereby proving the birationality of the
	affinization morphism.
	Second, it will ensure the verticality over $S$ of the
	blowup centers used below.
	
	In \S\ref{/klt/res/}, we construct a smooth projective
	equivariant compactification $W$ of $G$, equipped with
	a birational morphism $\beta\colon W\to X$ and a
	generically finite morphism $\tau\colon W\to Q$
	extending the central isogeny, such that the boundary
	$D=W\setminus G$ is a simple normal crossings divisor.
	In \S\ref{/klt/model/}, we show that the logarithmic
	cotangent bundle of $W$ is the pullback of that of $Q$.
	In particular, its total space
	\(U=\Tot(\Omega_W^1(\log D))\)
	admits a projective compactified moment map
	$\overline{\mu}_W\colon U\to S$.
	
	In \S\ref{/klt/bnd/}, we show that
	\(R\cong\Gamma(T^\ast W^\circ,\cO_{T^\ast W^\circ})\),
	where $W^\circ$ is obtained from $W$ by removing
	the boundary divisors exceptional over $X$.
	Although the passage from the ordinary to the
	logarithmic cotangent bundle provides a projective
	model over $S$, the natural morphism
	$T^\ast W^\circ\to U$ is not an open immersion along
	the remaining boundary divisors of $W^\circ$.
	We remedy this by blowing up $U$ along the total spaces
	of the kernels of the corresponding logarithmic
	residue maps.
	
	The resulting variety $V$ is smooth and projective
	over $S$. Writing $B$ for the sum of the strict
	transforms of the boundary divisors of $U$, we obtain
	\(V\setminus\Supp B\cong T^\ast W^\circ\) and
	\(K_V+B\sim 0\).
	The crucial feature of this construction is the
	distinction between the boundary $B$ and the
	exceptional divisors of the blowups:
	every log canonical center of $(V,B)$ dominates $S$,
	whereas all the exceptional divisors are vertical
	over $S$
	(Lemmas~\ref{/klt/model/images}
	and~\ref{/klt/bnd/bl}).
	
	In \S\ref{/klt/klt/}, we exploit this distinction
	to construct effective Cartier divisors $P$ and $P_1$
	on $V$ such that
	\(\Supp P=\Supp B\) and \(P_1\sim P\),
	where $P$ is big over $S$ and $\Supp P_1$ contains
	no log canonical center of $(V,B)$.
	The construction uses a very ample divisor on $W$
	supported on $D$
	(Lemma~\ref{/klt/model/ample}).
	The verticality of the exceptional divisors allows us
	to compensate for their negative coefficients by adding
	a suitable effective principal divisor pulled back
	from $S$, while the dominance of the log canonical
	centers over $S$ ensures that the resulting divisor
	$P_1$ contains none of them.
	
	For every sufficiently large integer $k$, the divisor
	\(\Delta_k=B-\frac{1}{k}P+\frac{2}{k}P_1\)
	is an effective boundary such that $(V,\Delta_k)$
	is klt (Lemma~\ref{/klt/klt/klt}).
	Moreover, \(k(K_V+\Delta_k)\sim P\),
	so the log canonical divisor $K_V+\Delta_k$
	is big over $S$.
	
	Finally, in \S\ref{/klt/lcm/}
	and \S\ref{/klt/pf/}, we apply the theory of relative
	log canonical models to $(V,\Delta_k)$.
	It follows from \cite[Theorem~1.2]{bchm10}
	that the section ring
	\(\mathcal A=
	\bigoplus_{m\geq 0}H^0(V,\cO_V(mP))\)
	is finitely generated, and that
	$V'=\Proj\mathcal A$ is the log canonical model
	of $(V,\Delta_k)$ over $S$, with the induced
	boundary $\Delta_k'$ making $(V',\Delta_k')$
	a klt pair.
	
	Let $s_P\in\mathcal A_1$ be the canonical section
	of $\cO_V(P)$ with zero divisor $P$.
	Since $\Supp P=\Supp B$, we have
	\(R\cong\Gamma(V\setminus\Supp P,\cO_V)
	\cong(\mathcal A[s_P^{-1}])_0\).
	Consequently, \(M\cong D_+(s_P)\subset V'\).
	This identification simultaneously establishes the
	finite generation and normality of $R$ and the
	existence of an effective $\Q$-divisor $\Delta_M$
	such that $(M,\Delta_M)$ is klt.
	
	\subsubsection{Symplectic geometry}
	
	The second part of the paper is devoted to the
	proofs of Theorems~\ref{/intr/thm:symp_sing}
	and~\ref{/intr/theo:ss}.
	We use the theory of reflexive differentials and
	their functorial pull-backs on klt base spaces,
	developed by Kebekus \cite{keb13}.
	The relevant results are recalled in
	\S\ref{/symp/refl/}.
	
	In \S\ref{/symp/form/}, we show that the rational
	$2$-form $\omega_M$ on $M$ induced by the canonical
	symplectic form on $T^\ast X$ is regular and
	non-degenerate on $M_\reg$.
	The key observation is that every codimension-one
	point of $M$ admits a preimage under the affinization
	morphism at which the induced homomorphism of local
	rings is an isomorphism
	(Lemma~\ref{/symp/form/surj_div}).
	This allows us to verify the regularity of $\omega_M$
	and the non-vanishing of its top exterior power in
	codimension one, without requiring the affinization
	morphism to be proper.
	
	In particular, we obtain $K_M\sim 0$.
	Together with the existence of the klt pair
	$(M,\Delta_M)$ established in
	Theorem~\ref{/intr/thm:main}, this implies that
	$M$ itself has klt singularities.
	The extension theorem for reflexive differentials
	then implies that $M$ has symplectic singularities,
	completing the proof of
	Theorem~\ref{/intr/thm:symp_sing}
	in \S\ref{/symp/symp_sing/}.
	
	For the proof of the semismall estimate, we work
	in the more general setting of an irreducible
	variety $\cM$ with symplectic singularities,
	birationally isomorphic to $T^\ast G$ as a
	Hamiltonian $G\times G$-variety.
	
	In \S\ref{/symp/leaf/}, combining Kaledin's results
	on symplectic leaves \cite{kal06} with the
	functoriality of pull-backs of reflexive differentials,
	we identify the intrinsic symplectic form on each
	leaf with the reflexive pull-back of the ambient
	symplectic form.
	
	The main step is the isotropy property established
	in \S\ref{/symp/isotr/}.
	Namely, let $Z$ be an irreducible component of a
	fiber of the moment map, and let $S'$ be the
	symplectic leaf meeting $Z$ in a dense open subset.
	We show that the smooth locus of $Z\cap S'$ is
	isotropic in $S'$
	(Proposition~\ref{/symp/isotr/main}).
	
	By functoriality of reflexive pull-backs, this assertion
	is reduced to the vanishing of the restriction of
	the symplectic form to a prime divisor on a smooth
	birational model of $\cM$ dominating $Z$.
	The essential technical ingredient is a computation
	of the Liouville form on $T^\ast G$ over a discrete
	valuation ring.
	Using the Smith normal form, the Bruhat decomposition,
	and the constancy of the moment map along the divisor,
	we show that the Liouville form has at most a
	logarithmic pole with constant residue and that its
	regular part specializes to a closed $1$-form
	(Lemma~\ref{/symp/isotr/tech}).
	Taking its exterior derivative gives the required
	vanishing.
	
	Finally, in \S\ref{/symp/pf/}, we combine this
	isotropy property with the Hamiltonian identities.
	For a smooth point $z\in Z\cap S'$ with moment-map
	value $\xi$, the restriction of the symplectic form
	to the tangent space of the $(G\times G)$-orbit
	through $z$ has rank $\dim\cO_\xi$.
	Choosing a symplectic subspace of this dimension
	inside the orbit tangent space, we show that
	$T_zZ$ is contained in its symplectic orthogonal.
	The isotropy of $T_zZ$ then gives
	\(2\dim Z+\dim\cO_\xi \mr \dim S' \mr \dim\cM\).
	Taking the maximum over the irreducible components
	of the fiber completes the proof of
	Theorem~\ref{/intr/theo:ss}. 
	
	\subsection{Some notations and conventions} \label{/intr/not/}
	
	Throughout the paper, all varieties are defined over $\C$.
	The connected reductive group $G$ is assumed to have positive
	dimension. For $G=\{1\}$, the assertions concerning the cotangent
	affinization and the semismall estimate are immediate.
	
	We usually denote vector bundles by calligraphic letters
	and their total spaces by the corresponding capital letters.
	For instance, given a vector bundle \(\cU\), we write
	\(U=\Tot(\cU)\) for its total space. 
	We use the same notation for a vector bundle and its
	associated locally free coherent sheaf. 
	For tangent and cotangent bundles, we will sometimes
	use the same notation for the bundle and its total space
	whenever no confusion is likely to arise.
	
	Unless otherwise specified, by a divisor we mean a Weil
	divisor. Whenever necessary, we explicitly indicate that
	a divisor is Cartier or \(\Q\)-Cartier.
	The symbol \(\sim\) denotes linear equivalence of divisors,
	and \(\sim_\Q\) denotes \(\Q\)-linear equivalence.
	
	Unless otherwise specified, the Lie algebra of an
	algebraic group is denoted by the corresponding lowercase
	Fraktur letter: for instance, \(\fg=\Lie G\) and
	\(\fh=\Lie H\).
	
	Throughout the paper, the two-sided \(G\times G\)-action
	on \(G\) is given by \((g_1,g_2)\cdot u=g_1ug_2^{-1}\).
	
	Whenever an arXiv link is provided in the bibliography,
	references to the corresponding article follow the numbering
	in its arXiv version.

	\medskip
	
	\tb{Acknowledgments}. The author is grateful to his advisor Michael Finkelberg for suggesting the problem concerning Coulomb branches of quiver gauge theories with framing related to $G_2$, for proposing to study the double Cayley Grassmannian in this context, and for many fruitful discussions. The present work grew out of a detailed study of the double Cayley Grassmannian. The author acknowledges the use of GPT-6.2 Astra (ChatGPT, OpenAI) for assistance in developing proof strategies for several key results of this paper.
	All AI-assisted arguments were carefully checked and revised by the author, who takes full responsibility for the mathematical content of the paper. This work is supported in part by the Moebius Contest Foundation for Young Scientists.
	
	
	\section{Birational geometry} \label{/klt/}
	
	\subsection{Reduction to the semisimple and toric factors} \label{/klt/red-ss-tor/}
	
	Let \(G\) be a connected complex reductive algebraic group.
	Recall that its derived subgroup \(G_{\der}\) is connected
	and semisimple, its connected center \(Z(G)^\circ\) is a torus,
	and the multiplication morphism
	\(Z(G)^\circ\times G_{\der}\to G\) is a central isogeny.
	The adjoint quotient \(G_{\ad}=G/Z(G)\) is a semisimple
	group of adjoint type, whereas the abelianization
	\(G_{\ab}=G/G_{\der}\) is a torus.
	The natural homomorphism
	\(\zeta\colon G\to G_{\ad}\times G_{\ab}\)
	is surjective with finite central kernel
	\(Z(G)\cap G_{\der}\), and hence is a central isogeny.
	In particular, \(\zeta\) is finite and \'etale. 
	The Lie algebra \(\fg\) of \(G\) decomposes as
	\(\fg=\fg_\ss\oplus\fz\), where
	\(\fg_\ss=[\fg,\fg]\) is semisimple and
	\(\fz=\Lie Z(G)^\circ\) is the center of \(\fg\).
	The differential of \(\zeta\) induces isomorphisms
	\(\fg_\ss\simeq\Lie G_\ad\) and
	\(\fz\simeq\Lie G_\ab\).
	
	Fix a faithful finite-dimensional algebraic representation
	\(\varrho_0\colon G_\ad\times G_\ab\inj\GL(\mathcal V)\)
	and set \(\varrho=\varrho_0\circ\zeta\).
	Since \(\zeta\) is a central isogeny, the representation
	\(\varrho\) is infinitesimally faithful. 
	We use $d\varrho$ to identify $\fg$ with its image
	in $\mathfrak{gl}(\cV)$ whenever convenient.
	The restriction of the trace form
	\(\kappa(A,B)=\tr_{\mathcal V}(AB)\) to \(\fg\)
	is a symmetric, non-degenerate, \(G\)-invariant bilinear
	form (see \cite[Proposition~2.2(1)]{km03}
	for non-degeneracy). By invariance of \(\kappa\), for any \(z\in\fz\) and
	\(x,y\in\fg\) we have
	\(\kappa(z,[x,y])=\kappa([z,x],y)=0\), since \(\fz\)
	is central. Thus the decomposition
	\(\fg=\fg_\ss\oplus\fz\) is \(\kappa\)-orthogonal,
	and the restrictions of \(\kappa\) to both summands
	are non-degenerate.
	
	Throughout the paper, we identify \(\fg^\ast\) with
	\(\fg\) via \(\kappa\), and similarly identify
	\(\fg_\ss^\ast\) with \(\fg_\ss\) and \(\fz^\ast\)
	with \(\fz\) via the corresponding restrictions
	of \(\kappa\).
	For the two-sided action, we identify
	\((\fg\oplus\fg)^\ast\) with \(\fg\oplus\fg\)
	via the signed bilinear form
	\(\kappa\oplus(-\kappa)\), given by
	\[
	((x_1,x_2),(y_1,y_2))
	\longmapsto
	\kappa(x_1,y_1)-\kappa(x_2,y_2).
	\]
	We use the analogous signed identifications for
	\(\fg_\ss\oplus\fg_\ss\) and \(\fz\oplus\fz\).
	
	\subsection{The wonderful compactification and the compactified moment map} \label{/klt/wond/}
	
	In this subsection, we construct an auxiliary smooth projective
	\(G\times G\)-variety \(Q\) equipped with a simple normal crossings
	boundary divisor \(D_Q\) such that the infinitesimal
	\(G\times G\)-action generates the logarithmic tangent bundle
	\(T_{D_Q}Q\). Using the central isogeny \(\zeta\) introduced in
	\S\ref{/klt/red-ss-tor/}, we treat the semisimple and toric
	factors separately and then combine the two constructions.
	The resulting logarithmic cotangent bundle gives rise to a
	projective morphism extending the usual moment map over the
	open orbit, which we call the \emph{compactified moment map}.
	The resulting compactified moment map will play a central
	role in the birational arguments of the subsequent subsections.
	
	For a smooth variety $Y$ with a reduced simple
	normal crossings divisor $D$, we write \(T_DY=T_Y(-\log D)\)
	for the logarithmic tangent bundle, i.e., the
	locally free sheaf of vector fields tangent to
	each irreducible component of $D$.
	Its dual is the logarithmic cotangent bundle
	\(T_D^\ast Y=\Omega_Y^1(\log D)\).
	
	\subsubsection{Semisimple case}  \label{/klt/wond/ss/}
	
	The construction of the compactified moment map in the
	semisimple case goes back to Ginzburg \cite[\S5.1--5.2]{gin89};
	we follow its exposition in \cite[\S2.2]{bal23}.
	
	Let \(K\) be a connected complex semisimple group of adjoint
	type with Lie algebra \(\fk\).
	It admits a smooth projective wonderful compactification
	\(Q_K\). Its boundary \(D_{Q_K}\) is a simple normal
	crossings divisor, and \(Q_K\) has a unique closed
	\(K\times K\)-orbit.
	See \cite[\S2.1]{bal23} and references therein for a
	discussion of the geometry of \(Q_K\). The infinitesimal \(K\times K\)-action generates the
	logarithmic tangent bundle \(T_{D_{Q_K}}Q_K\), i.e.,
	the infinitesimal action morphism
	\(\cO_{Q_K}\ot(\fk\op\fk)\to TQ_K\)
	factors through the inclusion
	\(T_{D_{Q_K}}Q_K\inj TQ_K\), and the induced morphism \(\cO_{Q_K}\ot(\fk\op\fk)\surj T_{D_{Q_K}}Q_K\)
	is an epimorphism of vector bundles
	(see \cite[\S2.2]{bal23}). Fix a non-degenerate invariant symmetric bilinear form
	on \(\fk\) and use the corresponding signed form to
	identify \((\fk\op\fk)^\ast\) with \(\fk\op\fk\). 
	Dualizing the above epimorphism, we obtain an embedding
	of vector bundles
	\(\cU_{Q_K}:=T_{D_{Q_K}}^\ast Q_K
	\inj\cO_{Q_K}\ot(\fk\oplus\fk)\),
	which induces a closed embedding of total spaces
	\(\Tot(\cU_{Q_K})\inj Q_K\times(\fk\times\fk)\).
	
	Over \(u\in K\), the fiber of \(\cU_{Q_K}\) is the graph
	\(\{(\Ad_u x,x):x\in\fk\}\)
	(see \cite[Rem.~2.3, (2.2)]{bal23}).
	The \(K\times K\)-orbits in \(Q_K\) are indexed by
	subsets \(J\) of the set of simple roots of \(K\).
	At a distinguished point $q_J$ of the orbit indexed by \(J\),
	the fiber of \(\cU_{Q_K}\) is
	\(\mathfrak p_J\times_{\mathfrak l_J}\mathfrak p_J^-\),
	where the fiber product is taken with respect to the
	natural projections from the opposite parabolic
	subalgebras onto their common Levi subalgebra
	(see \cite[\S2.2, (2.4)]{bal23}).
	The open orbit corresponds to the full set of simple
	roots, whereas the closed orbit corresponds to the
	empty set. In the latter case, the fiber at a
	distinguished point is
	\(\mathfrak b_+\times_{\ft_K}\mathfrak b_-\),
	where \(\mathfrak b_+\) and \(\mathfrak b_-\) are
	opposite Borel subalgebras with common Cartan
	subalgebra \(\ft_K\). 
	
	These descriptions are independent of the choice of
	the non-degenerate invariant symmetric bilinear form.
	Indeed, any two such forms on \(\fk\) differ by
	multiplication by non-zero scalars on the simple ideals
	of \(\fk\), and simultaneous rescaling of the corresponding
	simple ideals in both factors of \(\fk\oplus\fk\)
	preserves the above subspaces.
	
	By \cite[Lemmas~2.6, 2.7]{bal23}, the projection of
	\(\Tot(\cU_{Q_K})\) onto the second factor of
	\(Q_K\times(\fk\times\fk)\) has image the irreducible
	normal affine variety
	\(S_K:=\fk\times_{\fk\sslash K}\fk\), where
	\(\fk\sslash K=\Spec\C[\fk]^K\).
	The resulting morphism
	\(\o{\mu}_{Q_K}\colon\Tot(\cU_{Q_K})\to S_K\)
	is called the \emph{compactified moment map}
	(cf.~\cite[\S2.2, (2.5)]{bal23}).
	Since \(Q_K\) is projective and
	\(\Tot(\cU_{Q_K})\) is closed in \(Q_K\times S_K\),
	the compactified moment map is projective. 
	
	We have \(\dim S_K=2\dim K-\rk K\).
	Indeed, over the regular semisimple locus of the first
	factor, the fibers of the projection \(S_K\to\fk\)
	are regular semisimple adjoint orbits of dimension
	\(\dim K-\rk K\). Since \(S_K\) is irreducible, the assertion follows.
	
	In what follows, we take \(K=G_\ad\) and
	\(\fk=\fg_\ss\), equipped with the invariant form
	\(\kappa|_{\fg_\ss}\), and denote \(Q_K\), \(D_{Q_K}\),
	\(\cU_{Q_K}\), \(\o{\mu}_{Q_K}\), and \(S_K\) by
	\(Q_\ss\), \(D_\ss\), \(\cU_\ss\), \(\o{\mu}_\ss\),
	and \(S_\ss\), respectively.
	
	\subsubsection{Toric case} \label{/klt/wond/t/}
	
	Recall that \(G_\ab\) is a torus, and fix an isomorphism
	\(G_\ab \cong \G_m^d\). The group \(\G_m\) admits a \(\G_m\times\G_m\)-equivariant
	compactification \(\P^1\) with the two-sided action \((a_1,a_2)\cdot(t_0:t_1)=(a_1t_0a_2^{-1}:t_1)\).
	It follows that \(Q_\ab=(\P^1)^d\) is a smooth
	projective \(G_\ab\times G_\ab\)-equivariant
	compactification of \(G_\ab\).
	Its reduced boundary divisor \(D_\ab=\sum_{i=1}^d p_i^{-1}(\{0,\infty\})\),
	where \(p_i\colon Q_\ab\to\P^1\) is the projection
	onto the \(i\)-th factor, has simple normal crossings.
	By construction, the \(G_\ab\times G_\ab\)-action on
	\(Q_\ab\) factors through the homomorphism
	\(G_\ab\times G_\ab\to G_\ab\),
	\((a_1,a_2)\mapsto a_1a_2^{-1}\).
	
	\begin{lem} \label{/klt/wond/ab_gen}
		The infinitesimal \(G_\ab\)-action
		trivializes the logarithmic tangent bundle
		\(T_{D_\ab}Q_\ab\), i.e., the natural morphism
		\(\cO_{Q_\ab}\ot\fz\longrightarrow T_{D_\ab}Q_\ab\)
		is an isomorphism, where we use the identification
		\(\fz\simeq\Lie G_\ab\).
	\end{lem}
	
	\begin{proof}
		The case \(d=0\) is trivial.
		Consider first the case \(d=1\).
		On the standard affine charts \(C_0=\{t_1\ne 0\}\)
		and \(C_\infty=\{t_0\ne 0\}\), with coordinates
		\(t=\f{t_0}{t_1}\) and \(s=\f{t_1}{t_0}\), respectively,
		the boundary divisor is given by \(t=0\) and \(s=0\),
		respectively. The infinitesimal \(\G_m\)-action defines
		a global vector field \(\xi\) whose restrictions to
		\(C_0\) and \(C_\infty\) are \(t\partial_t\) and
		\(-s\partial_s\), respectively.
		Since these are local generators of
		\(T_{\{0,\infty\}}\P^1\), the vector field \(\xi\)
		trivializes this line bundle.
		
		In the general case, denoting by
		\(p_i\colon Q_\ab\to\P^1\) the projection onto the
		\(i\)-th factor, we have
		\(T_{D_\ab}Q_\ab\cong
		\bigoplus_{i=1}^d p_i^\ast T_{\{0,\infty\}}\P^1\).
		Each summand is trivialized by the vector field induced
		by the infinitesimal action of the corresponding factor
		\(\G_m\subset G_\ab\).
		Consequently, the natural morphism
		\(\cO_{Q_\ab}\ot\fz\to T_{D_\ab}Q_\ab\)
		is an isomorphism, as claimed.
	\end{proof}
	
	Dualizing the isomorphism of
	Lemma~\ref{/klt/wond/ab_gen}, we obtain an isomorphism
	\(\cU_\ab:=T_{D_\ab}^\ast Q_\ab
	\iso\cO_{Q_\ab}\ot\fz\), where we identify
	\(\fz^\ast\) with \(\fz\) via the non-degenerate
	form \(\kappa|_\fz\).
	
	The infinitesimal \(G_\ab\times G_\ab\)-action induces
	an epimorphism of vector bundles
	\(\cO_{Q_\ab}\ot(\fz\op\fz)\surj T_{D_\ab}Q_\ab\),
	which, under the trivialization of the logarithmic
	tangent bundle, is given by \((x,y)\mapsto x-y\).
	Dualizing and using the signed identification of
	\((\fz\op\fz)^\ast\) with \(\fz\op\fz\) introduced
	in \S\ref{/klt/red-ss-tor/}, we obtain an embedding
	of vector bundles
	\(\cU_\ab\inj\cO_{Q_\ab}\ot(\fz\op\fz)\).
	The induced closed embedding of total spaces factors as
	\[
	\Tot(\cU_\ab)
	\iso Q_\ab\times\fz
	\xrightarrow{\id_{Q_\ab}\times\De_\fz}
	Q_\ab\times(\fz\times\fz),
	\]
	where \(\De_\fz \colon\fz\inj\fz\times\fz\) is the
	diagonal inclusion. Composing this embedding with the projection onto
	the second factor, we obtain the compactified moment
	map \(\o{\mu}_\ab\colon\Tot(\cU_\ab)\to\fz\times\fz\).
	Its image is the diagonal
	\(\De\fz\subset\fz\times\fz\), and the induced morphism
	\(\o{\mu}_\ab\colon\Tot(\cU_\ab)\to\De\fz\)
	is identified with the projection
	\(Q_\ab\times\fz\to\fz\).
	In particular, it is projective.
	
	\subsubsection{General case} \label{/klt/wond/gen/}
	
	Set \(Q=Q_\ss\times Q_\ab\).
	The central isogeny \(\zeta\) introduced in
	\S\ref{/klt/red-ss-tor/} induces a \(G\times G\)-action
	on \(Q\) via the homomorphism \(\zeta\times\zeta\).
	Thus \(Q\) is a smooth projective \(G\times G\)-equivariant
	compactification of \(G_\ad\times G_\ab\).
	Its reduced boundary divisor \(D_Q=(D_\ss\times Q_\ab)+(Q_\ss\times D_\ab)\)
	has simple normal crossings.
	
	As in the proof of Lemma~\ref{/klt/wond/ab_gen},
	the logarithmic tangent bundle \(T_{D_Q}Q\) is the
	direct sum of the pull-backs of \(T_{D_\ss}Q_\ss\)
	and \(T_{D_\ab}Q_\ab\).
	Consequently, the infinitesimal \(G\times G\)-action
	induces an epimorphism of vector bundles
	\(\cO_Q\ot(\fg\op\fg)\surj T_{D_Q}Q\).
	Dualizing, we obtain an embedding of vector bundles
	\(\cU_Q:=T_{D_Q}^\ast Q\inj
	\cO_Q\ot(\fg\op\fg)\), which induces a closed
	embedding of total spaces
	\(\Tot(\cU_Q)\inj Q\times(\fg\times\fg)\).
	Composing with the projection onto the second factor,
	we obtain the compactified moment map
	\(\o{\mu}_Q\colon\Tot(\cU_Q)\to\fg\times\fg\).
	
	Under the natural identifications
	\(\Tot(\cU_Q)\cong
	\Tot(\cU_\ss)\times\Tot(\cU_\ab)\) and
	\(\fg\times\fg\cong
	(\fg_\ss\times\fg_\ss)\times(\fz\times\fz)\),
	the morphism \(\o{\mu}_Q\) is identified with
	\(\o{\mu}_\ss\times\o{\mu}_\ab\).
	In particular, its image is
	\[
	S:=S_\ss\times\De\fz
	\cong S_\ss\times\fz
	\cong \fg\times_{\fg\sslash G}\fg,
	\]
	where the last identification follows from
	\(\fg\sslash G\cong
	(\fg_\ss\sslash G_\ad)\times\fz\).
	Thus \(S\) is an irreducible normal affine variety,
	and the compactified moment map
	\(\o{\mu}_Q\colon\Tot(\cU_Q)\to S\)
	is projective and surjective. Moreover, we have
	\(\dim S=2\dim G-\rk G\).
	Indeed, writing \(r_\ss=\rk G_\ad\) and
	\(d=\dim G_\ab\), we obtain \(\dim S
	=2\dim G_\ad-r_\ss+d
	=2\dim G-\rk G\).

	\subsubsection{Relation with the usual moment map} \label{/klt/wond/m/}
	
	Dualizing the natural inclusion
	\(T_{D_Q}Q\inj TQ\), we obtain a morphism
	of vector bundles \(T^\ast Q\to\cU_Q\),
	which induces a morphism of total spaces
	\(\io_Q\colon\Tot(T^\ast Q)\to\Tot(\cU_Q)\).
	Its restriction over the open orbit
	\(G_\ad\times G_\ab\) is an isomorphism.
	
	Since \(Q\) is equipped with a \(G\times G\)-action,
	\(T^\ast Q\) is naturally a Hamiltonian
	\(G\times G\)-variety
	(see \cite[\S1.4, Example~1.4.7]{cg97}).
	Denote the corresponding moment map by
	\(\mu_Q\colon\Tot(T^\ast Q)\to\fg\times\fg\).
	Recall that the canonical moment map for the cotangent
	bundle $T^\ast Y$ of a smooth \(H\)-variety $Y$ is obtained by dualizing
	the infinitesimal action morphism
	\(\cO_Y\ot\fh\to TY\), passing to total spaces, and
	composing with the projection onto \(\fh^\ast\), cf. \cite[Prop.~1.4.8]{cg97}.
	In our case, dualizing
	the factorization of the infinitesimal action morphism
	\[
	\cO_Q\ot(\fg\oplus\fg)
	\longrightarrow T_{D_Q}Q
	\longrightarrow TQ
	\]
	yields the equality
	\(\mu_Q=\o{\mu}_Q\circ\io_Q\).
	This explains the terminology
	''compactified moment map''.
	
	Under the left trivialization $T^\ast G \simeq G \times\fg$,
	where we identify \(\fg^\ast\) with \(\fg\) via
	\(\kappa\), the Hamiltonian function corresponding to
	$(y_1,y_2)\in\fg\op\fg$ is
	\(
	\kappa(\Ad_u x,y_1)-\kappa(x,y_2).
	\)
	Thus the signed identification of
	$(\fg\op\fg)^\ast$ with $\fg\op\fg$ gives the particularly
	convenient formula
	\(
	\mu(u,x)=(\Ad_u x,x)
	\) for the moment map.
	Since the inverse image of the open orbit in
	\(\Tot(\cU_Q)\) is dense and \(\o{\mu}_Q\) is
	surjective onto \(S\), the variety \(S\) is the
	closure of the image of the ordinary moment map on
	\(T^\ast(G_\ad\times G_\ab)\).
	Since \(\zeta\) is a central isogeny, the adjoint
	actions of \(G\) and \(G_\ad\times G_\ab\) on
	\(\fg\) have the same orbits.
	Consequently, \(S\) is also the closure of the image
	of the moment map on \(T^\ast G\).

	\subsection{Liu's lemma and birationality} \label{/klt/bir/}
	
	In this subsection, we establish the birationality of the
	affinization morphism \(\alpha\colon T^\ast X\to M\).
	The key ingredient is a dimension estimate due to Liu
	for the image under the moment map of the restriction
	of the cotangent bundle to a boundary divisor.
	This estimate allows us to construct a dense affine
	principal open subset of \(T^\ast X\) contained in
	\(T^\ast G\).
	
	\begin{lem}[\cite{liu23}] \label{/klt/bir/im}
		Let $W$ be a smooth projective $G\times G$-equivariant
		compactification of $G$, and let $F$ be an irreducible
		component of the boundary $W\sm G$. Then $\dim \mu_W(T^\ast W |_{F}) < \dim S$, where $\mu_W$ is the moment map of $G \times G$-action on $T^\ast W$.
	\end{lem}
	
	\begin{proof}
		The variety \(W\) is spherical, since the product
		of opposite Borel subgroups of \(G\) has an open
		orbit in \(G\). Moreover, \(F\) is a
		\(G\times G\)-invariant prime divisor, since
		\(G\times G\) is connected and the boundary
		is pure of codimension one
		(see \cite[Prop.~3.3]{liu23}).
		Since \(T^\ast G\) is dense in \(T^\ast W\),
		it follows from \S\ref{/klt/wond/m/} that
		\(\overline{\mu_W(T^\ast W)}=S\).
		By \cite[Prop.~3.10]{liu23}, the complexity and rank
		of $W$ and $F$
		satisfy \(c(W)=c(F)=0, r(F)=r(W)-1\).
		Hence \cite[Lemma~3.7]{liu23} gives
		\(\dim\mu_W(T^\ast W|_F)
		<\dim\mu_W(T^\ast W)\).
	\end{proof}
	
	\begin{proof}[Proof of birationality in Theorem \ref{/intr/thm:main}]
		At this stage we regard $M=\Spec R$ as an integral
		affine scheme, without assuming that $R$ is finitely
		generated. The argument below proves birationality
		in the sense that $\a$ induces an isomorphism
		between dense open subschemes.
		
		Let \(\mu_X\colon T^\ast X\to S\) be the moment
		map for the \(G\times G\)-action, regarded as
		a dominant morphism onto its image closure. 
		By Lemma~\ref{/klt/bir/im}, the union
		\(\bigcup_F\overline{\mu_X(T^\ast X|_F)}\), where
		$F$ runs through the set of irreducible components of $X \sm G$,
		is a proper closed subset of the irreducible affine
		variety $S$. Hence its defining ideal in $\C[S]$
		contains a nonzero element $s$. 
		Since \(\mu_X\) is dominant, we may identify \(s\)
		with its non-zero pullback in \(\C[T^\ast X]\).
		It follows that \((T^\ast X)_s=(T^\ast G)_s\),
		where the subscript \(s\) denotes the principal
		open subset defined by \(s\). 
		By flat base change for global sections
		(see \cite[Lemma~02KH]{stacks}), we have
		\(\C[T^\ast X]_s\cong\C[(T^\ast X)_s]
		=\C[(T^\ast G)_s]\).
		Since \(T^\ast G\) is affine, so is
		\((T^\ast G)_s\).
		Consequently, the restriction of the affinization
		morphism \(\alpha\colon T^\ast X\to M\) induces
		an isomorphism \((T^\ast X)_s \iso M_s\).
		Hence \(\alpha\) is birational.
	\end{proof}
	
	\subsection{Equivariant resolution} \label{/klt/res/}
	
	In this subsection, we construct a smooth projective
	\(G\times G\)-equivariant compactification \(W\) of \(G\)
	dominating both \(X\) and \(Q\), with simple normal
	crossing boundary.
	We have natural \(G\times G\)-equivariant open immersions
	\(G\inj X\) and \(G_\ad\times G_\ab\inj Q\).
	Let \(W'\) be the closure in \(X\times Q\) of the graph
	of the morphism \(G \to G_\ad\times G_\ab \inj Q\).
	Let \(D_X\) be the reduced boundary divisor of \(X\).
	Recall that \(X\sm G\) is pure of codimension one
	(see \cite[Prop.~3.3]{liu23}).
	
	\begin{lem} \label{/klt/res/lem}
		There exists a smooth projective \(G\times G\)-equivariant
		compactification \(W\) of \(G\) and proper
		\(G\times G\)-equivariant morphisms
		\(\b\colon W\to X\) and \(\tau\colon W\to Q\)
		such that:
		\begin{itemize}
			\item[(a)] \(\b\) is birational and induces
			an isomorphism \(\b^{-1}(G)\iso G\);
			
			\item[(b)] \(\tau\) is generically finite and
			\(\tau^{-1}(G_\ad\times G_\ab)=G\subset W\);
			
			\item[(c)] The reduced divisor associated with
			\(\b^\ast D_X+\tau^\ast D_Q\) has simple
			normal crossings.
		\end{itemize}
	\end{lem}
	
	\begin{proof}
		Let \(\b'\colon W'\to X\) and \(\tau'\colon W'\to Q\)
		be the natural projections.
		By construction, \(\b'\) is birational and \(\tau'\)
		is generically finite, since their restrictions to the
		open orbit are the identity morphism of \(G\) and
		the central isogeny \(\zeta\), respectively.
		Every boundary \(G\times G\)-orbit in \(W'\) has
		dimension strictly less than \(\dim G\).
		Since an equivariant morphism maps each orbit
		surjectively onto an orbit, no boundary orbit in \(W'\)
		can map into the open orbit of either \(X\) or \(Q\).
		Thus \((\b')^{-1}(G)=G\) and
		\((\tau')^{-1}(G_\ad\times G_\ab)=G\).
		
		We apply the canonical embedded resolution theorem
		\cite[Theorem~1.0.2]{wlo05} to the closed subvariety
		\(W'\) of the smooth projective variety \(Z=X\times Q\).
		We obtain a smooth projective variety \(\t{Z}\),
		constructed from \(Z\) by a sequence of blow-ups,
		such that the strict transform \(W_0\) of \(W'\)
		is smooth.
		The induced morphism \(\rho_0\colon W_0\to W'\)
		is proper, birational and \(G\times G\)-equivariant,
		and is an isomorphism over \(W'_\reg\).
		In particular, it is an isomorphism over the open
		\(G\times G\)-orbit.
		Thus \(W_0\) is a smooth projective
		\(G\times G\)-equivariant compactification of \(G\).
		
		Consider the effective Cartier divisor
		\(D_0=\rho_0^\ast((\b')^\ast D_X+(\tau')^\ast D_Q)\)
		and its ideal sheaf \(\cI=\cO_{W_0}(-D_0)\).
		Applying \cite[Theorem~1.0.1]{wlo05} to \(\cI\),
		we obtain a proper birational \(G\times G\)-equivariant
		morphism \(\rho\colon W\to W_0\), given by a sequence
		of blow-ups with smooth centers, such that
		\(\cI\cO_W\) is the ideal sheaf of an effective
		Cartier divisor with simple normal crossing support.
		In particular, \(W\) is smooth and projective.
		The isomorphism locus of the proper birational
		equivariant morphism $\rho$ is a nonempty
		$G\times G$-stable open subset of $W_0$.
		It intersects the open orbit $G$ and hence
		contains all of $G$.
		Thus \(W\) is again a \(G\times G\)-equivariant
		compactification of \(G\).
		Set \(\b=\b'\circ\rho_0\circ\rho\) and
		\(\tau=\tau'\circ\rho_0\circ\rho\).
		By construction, \(\b\) and \(\tau\) satisfy
		assertions (a) and (b).
		Since \(\cI\cO_W=
		\cO_W(-\b^\ast D_X-\tau^\ast D_Q)\),
		assertion (c) follows from the construction of
		\(\rho\).
	\end{proof}
	
	We henceforth fix a compactification \(W\) and morphisms
	\(\b,\tau\) as in Lemma~\ref{/klt/res/lem}.
	Let \(D_1,\ld,D_s\) be the irreducible components of
	the boundary \(W\sm G\).
	By assertions (a) and (b) of the lemma, we have
	\(\Supp(\b^\ast D_X)=\Supp(\tau^\ast D_Q)=W\sm G\).
	Consequently, \(D:=D_1+\ld+D_s\) is a simple normal
	crossing divisor by assertion (c).

	\subsection{A projective model for logarithmic covectors} \label{/klt/model/}
	
	Since \(\Supp(\tau^\ast D_Q)=\Supp D\), the morphism $\tau$ defines a morphism of snc pairs
	$(W,D)\to(Q,D_Q)$. Pullback of logarithmic differential forms therefore
	defines a bundle morphism \(\tau^\ast\cU_Q\longrightarrow\Omega_W^1(\log D)\), see \cite[Fact~2.9]{gkk10}.
	In dual notation the composition
	\[
	\cO_W\otimes (\fg \op \fg) \longrightarrow T_D W
	\xrightarrow{d_{\log}\tau} \tau^\ast T_{D_Q} Q
	\]
	is the pullback of the infinitesimal action on \(Q\). The first arrow
	exists because the action preserves each \(D_i\). The composition is
	surjective since it is obtained by applying $\tau^\ast$ to an epimorphism of locally free coherent sheaves $\cO_Q \ot (\fg \op \fg) \sur T_{D_Q} Q$. The second arrow is therefore an epimorphism between
	locally free sheaves of the same rank \(\dim G\), hence
	it is an isomorphism. In particular, the infinitesimal
	action morphism
	\(\cO_W\ot(\fg\oplus\fg)\to T_DW\)
	is an epimorphism. Dually, we obtain an isomorphism
	\(\cU:=\Omega_W^1(\log D)\cong\tau^\ast\cU_Q\)
	and an embedding of vector bundles
	\(\cU\inj\cO_W\ot(\fg\oplus\fg)\).
	Passing to total spaces, we obtain a closed embedding
	\(U:=\Tot(\cU)\inj W\times(\fg\times\fg)\).
	
	The above isomorphism \(\cU\cong\tau^\ast\cU_Q\)
	is compatible with the embeddings of these bundles
	into the corresponding trivial bundles.
	Consequently, the projection
	\(U\inj W\times(\fg\times\fg)\to\fg\times\fg\)
	factors through the compactified moment map
	\(\o{\mu}_Q\colon U_Q\to\fg\times\fg\)
	via the natural morphism \(U\to U_Q\), where $U_Q = \Tot(\cU_Q)$.
	Since \(\tau\) is surjective, so is \(U\to U_Q\).
	It follows that the image of the projection
	\(U\to\fg\times\fg\) is precisely \(S\).
	We denote the resulting morphism by
	\(\o{\mu}_W\colon U\to S\).
	It is projective, since it is the composition of
	the closed embedding \(U\inj W\times S\)
	and the projection \(W\times S\to S\).
	As in \S\ref{/klt/wond/m/}, we have the ordinary
	moment map \(\mu_W\colon T^\ast W\to S\) and a natural
	morphism \(\io_W\colon T^\ast W\to U\) satisfying
	\(\o{\mu}_W\circ\io_W=\mu_W\).

	\begin{lem} \label{/klt/model/glob_gen}
		(i) There exists an effective Cartier
			divisor \(F_\ss\) on \(Q_\ss\) with
			\(\Supp(F_\ss)=\Supp(D_\ss)\) such that
			\(\cO_{Q_\ss}(F_\ss)\) is globally generated.
		(ii) There exists an effective Cartier
			divisor \(F_\ab\) on \(Q_\ab\) with
			\(\Supp(F_\ab)=\Supp(D_\ab)\) such that
			\(\cO_{Q_\ab}(F_\ab)\) is globally generated.
	\end{lem}
	
	\begin{proof}
		If either of the factors \(Q_\ss\) or \(Q_\ab\)
		is a point, the corresponding assertion holds with
		the zero divisor.
		
		\medskip
		
		(i) Consider the composition
		\[
		\varphi\colon
		\cU_\ss\inj
		\cO_{Q_\ss}\ot(\fg_\ss\oplus\fg_\ss)
		\xrightarrow{\operatorname{pr}_2}
		\cO_{Q_\ss}\ot\fg_\ss.
		\]
		Both bundles have rank \(n_\ss=\dim G_\ad\).
		Taking the top exterior power and fixing an
		identification \(\bigwedge^{n_\ss}\fg_\ss\cong\C\),
		we obtain a global section
		\(\sigma:=\det\varphi\in
		H^0(Q_\ss,(\det(\cU_\ss))^\vee)\).
		
		We claim that \(\sigma\) vanishes precisely along
		the boundary of \(Q_\ss\).
		Indeed, for every point \(u\in G_\ad\subset Q_\ss\),
		we have
		\((\cU_\ss)_u=
		\{(\Ad_u x,x)\mid x\in\fg_\ss\}\).
		Hence the second projection induces an isomorphism
		\((\cU_\ss)_u\iso\fg_\ss\), and \(\sigma\)
		does not vanish on the open orbit.
		
		On the other hand, let \(q_J\) be the distinguished
		point of a boundary orbit, see
		\S\ref{/klt/wond/ss/}.
		By the description of the fibers of \(\cU_\ss\),
		we have
		\((\cU_\ss)_{q_J}=
		\fp_J\times_{\fl_J}\fp_J^-\).
		Consequently,
		\(\operatorname{Im}(\varphi_{q_J})=\fp_J^-\).
		Since \(\fp_J^-\) is a proper parabolic subalgebra
		of \(\fg_\ss\), we have
		\(\rk(\varphi_{q_J})<n_\ss\), and hence
		\(\sigma(q_J)=0\).
		Since \(\varphi\) is equivariant, its rank is
		constant along each orbit.
		Thus \(\sigma\) vanishes precisely on the boundary.
		
		Set \(F_\ss:=\operatorname{div}(\sigma)\).
		Then \(\Supp(F_\ss)=\Supp(D_\ss)\) and
		\(\cO_{Q_\ss}(F_\ss)\cong(\det(\cU_\ss))^\vee\).
		Since \(\cU_\ss^\vee=T_{D_\ss}Q_\ss\) is globally
		generated by the infinitesimal \(G_\ad\times G_\ad\)-action,
		so is its determinant
		\(\det(\cU_\ss^\vee)\cong(\det(\cU_\ss))^\vee\).
		This proves (i).
		
		\medskip
		
		(ii) The product of the two homogeneous coordinates
		on each \(\P^1\) is a section of \(\cO(2)\)
		with simple zeros at \(\{0,\infty\}\).
		Their exterior product gives a section of the
		globally generated line bundle
		\(\cO(2,\ldots,2)\) whose zero divisor \(F_\ab\)
		has support equal to the boundary of \(Q_\ab\).
	\end{proof}

	\begin{lem}\label{/klt/model/ample}
		There are positive integers \(a_1,\ldots,a_s\) such that
		\(A=\sum_{i = 1}^s a_iD_i\) is very ample on \(W\).
	\end{lem}
	
	\begin{proof}
		Fix divisors \(F_\ss,F_\ab\) as in
		Lemma~\ref{/klt/model/glob_gen}.
		Denote the two projections by
		\(\pi_\ss\colon Q\to Q_\ss\) and
		\(\pi_\ab\colon Q\to Q_\ab\), and set
		\(F=\tau^\ast(\pi_\ss^\ast F_\ss+
		\pi_\ab^\ast F_\ab)=\sum_i f_iD_i\).
		Since the support of
		\(\pi_\ss^\ast F_\ss+\pi_\ab^\ast F_\ab\)
		is precisely the boundary of \(Q\), we have
		\(f_i>0\) for every \(i\).
		Moreover, \(\cO_W(F)\) is globally generated,
		since pullbacks and tensor products preserve
		global generation.
		
		Since \(W\) is projective, there exists a very ample
		line bundle \(\cB=\cO_W(B)\) on \(W\).
		It follows from \cite[Corollary]{pop23} that
		\(\Pic(G)\cong
		\Hom_\text{alg}(\pi(G_\der),\C^\times)\), see~\S\ref{/klt/red-ss-tor/}
		for the definition of $G_\der$. Here $\pi(G_\der)$ denotes
		the kernel of the simply connected covering of $G_\der$.
		In particular,
		\(\pi(G_\der)\) is finite, and hence
		\(\Pic(G)\) is finite.
		Replacing \(B\) by a sufficiently divisible positive
		multiple, we may assume that \(B|_G\sim 0\).
		By the standard exact sequence
		\(\bigoplus_i\Z D_i\to\Pic(W)\to\Pic(G)\to 0\),
		we have \(B\sim\sum_i b_iD_i\) for some
		\(b_i\in\Z\).
		Replacing \(B\) by a linearly equivalent divisor,
		we may assume that \(B=\sum_i b_iD_i\). 
		
		Since \(B\) is ample and \(\cO_W(F)\) is globally
		generated, \(B+dF\) is ample for every
		non-negative integer \(d\)
		(see \cite[Lemma~0890]{stacks}).
		Taking \(d\gg 0\), we obtain an ample divisor
		\(B+dF=\sum_i(b_i+df_i)D_i\) with strictly positive
		coefficients.
		A sufficiently large positive multiple of this
		divisor gives the desired very ample divisor \(A\).
	\end{proof}
	
	Let $p\colon U\to W$ be the vector bundle projection.
	
	\begin{lem}\label{/klt/model/images}
		If \(Z\) is an irreducible component of a nonempty intersection of
		boundary components on \(W\), then \(\o{\mu}_W(p^{-1}Z)=S\).
		For each \(i\), let \(C_i\subset p^{-1}D_i\) be the kernel of the
		residue along \(D_i\), taken in the total space of the log bundle.
		Then \(\o{\mu}_W(C_i)\) is a proper closed subset of \(S\).
	\end{lem}
	
	Recall that
	\(S=\fg\times_{\fg\sslash G}\fg
	\cong
	(\fg_\ss\times_{\fg_\ss\sslash G_\ad}\fg_\ss)
	\times\De\fz\).
	
	\begin{rem}
		Recall that the logarithmic residue along $D_i$ defines
		a surjective homomorphism
		\[
		\operatorname{res}_{D_i}\colon
		\Omega_W^1(\log D)|_{D_i}
		\longrightarrow \mathcal O_{D_i}.
		\]
		Locally, if $D_i=\{t_i=0\}$, this homomorphism sends a logarithmic differential \(\eta=u_i\frac{dt_i}{t_i}+\eta'\), where $\eta'$ has no logarithmic pole along $D_i$, to $u_i|_{D_i}$. We denote by $C_i$ the total space of the kernel of $\operatorname{res}_{D_i}$. Thus $C_i$ is a vector subbundle of rank $\dim G -1$ of $p^{-1}(D_i)$, locally defined in $U$ by the equations $t_i=u_i=0$. In particular, $C_i$ is smooth, irreducible,
		and of codimension two in $U$.
	\end{rem}
	
	\begin{proof}[Proof of Lemma~\ref{/klt/model/images}]
		Since \(G\times G\) is connected and each boundary
		divisor is \(G\times G\)-stable, so is \(Z\).
		Moreover, \(Z\) is projective.
		Hence its image in \(Q\) is closed, nonempty and
		\(G\times G\)-stable.
		This image contains a closed orbit of \(Q\).
		Such an orbit is a product of the unique closed orbit
		of \(Q_\ss\) and a torus-fixed point \(q_\ab\in Q_\ab\).
		Choose \(w\in Z\) such that
		\(\tau(w)=(q_\varnothing,q_\ab)\), where
		\(q_\varnothing\) is the distinguished point of the
		closed orbit of \(Q_\ss\), see \S\ref{/klt/wond/ss/}. 
		By the description of the fibers of \(\cU_Q\) and
		the isomorphism \(\cU\cong\tau^\ast\cU_Q\),
		the fiber \(\cU_w\) contains
		\(\De\ft\times\De\fz\), where \(\ft\subset\fg_\ss\)
		is the chosen Cartan subalgebra.
		Its \(G\times G\)-translates contain all pairs of
		conjugate regular semisimple elements, which form
		a dense subset of \(S\).
		Since \(\o{\mu}_W\) is projective, the image
		\(\o{\mu}_W(p^{-1}Z)\) is closed.
		Consequently, \(\o{\mu}_W(p^{-1}Z)=S\).
		
		Now we prove the second assertion.
		Recall that the morphism \(\io_W\colon T^\ast W\to U\)
		is induced by the inclusion of ordinary differential
		forms into logarithmic differential forms and satisfies
		\(\o{\mu}_W\circ\io_W=\mu_W\).
		Since ordinary differential forms have zero logarithmic
		residue, we have
		\(\io_W(T^\ast W|_{D_i})\subset C_i\).
		Over the dense open subset
		\(D_i^\circ:=D_i\sm\bigcup_{j\ne i}D_j\),
		the divisor \(D_i=\{t=0\}\) is the only local boundary
		component.
		Under \(\io_W\), the coefficient \(v\) of \(dt\)
		maps to the coefficient \(u=tv\) of \(\f{dt}{t}\),
		while the other coefficients remain unchanged.
		Thus the image of \(T^\ast W|_{D_i^\circ}\)
		is precisely \(C_i|_{D_i^\circ}\).
		Since \(C_i\) is irreducible, it follows that
		\(\overline{\io_W(T^\ast W|_{D_i})}=C_i\).
		By properness of \(\o{\mu}_W\), we obtain
		\(\o{\mu}_W(C_i)=
		\overline{\mu_W(T^\ast W|_{D_i})}\).
		The latter is a proper closed subset of \(S\)
		by Lemma~\ref{/klt/bir/im} applied to \(D_i\).
	\end{proof}

	\subsection{A boundary complement for the ordinary cotangent ring} \label{/klt/bnd/}
	
	Let \(I\) be the set of indices \(i\) for which \(\beta(D_i)\) is a
	divisor on \(X\), and set
	\[
	W^\circ = W\setminus\bigcup_{j\notin I}D_j,\qquad U_i=p^{-1}(D_i) .
	\]
	Let \(O\subset X\) be the maximal open set over which \(\beta\) is an
	isomorphism. It contains \(G\) and every codimension-one point of
	\(X\). 
	
	\begin{lem} \label{/klt/bnd/X->W}
		We have
		\(\Gamma(T^\ast X,\cO_{T^\ast X})
		=\Gamma(T^\ast O,\cO_{T^\ast O})
		=\Gamma(T^\ast W^\circ,\cO_{T^\ast W^\circ})\)
		as subrings of the common rational function field
		\(\C(T^\ast G)\).
	\end{lem}
	
	\begin{proof}
		Since \(X\sm O\) has codimension at least two in \(X\),
		its inverse image under the cotangent bundle projection
		has codimension at least two in \(T^\ast X\).
		The first equality therefore follows from normality.
		Let us prove the second equality.
		Since $\b$ is an isomorphism over $O$, the generic
		point of an exceptional divisor $D_j$, $j\notin I$,
		cannot belong to $\b^{-1}(O)$.
		As $D_j\cap\b^{-1}(O)$ is open in the irreducible
		variety $D_j$, it follows that this intersection
		is empty. Hence \(\b^{-1}(O)\sb W^\circ\).
		Since $\b^{-1}(O)$ contains $G$, every prime
		divisor contained in its complement must be a
		boundary divisor. By construction of $W^\circ$ and $O$, after removing the $D_j$ with $j\notin I$, none
		of the remaining boundary divisors is contained
		in the complement of $\b^{-1}(O)$.
		Therefore \(\codim_{W^\circ}
		\bigl(W^\circ\sm\b^{-1}(O)\bigr)\br2\).
		By normality, we obtain
		\(\Gamma(T^\ast W^\circ,\cO_{T^\ast W^\circ})
		=\Gamma(T^\ast\b^{-1}(O),
		\cO_{T^\ast\b^{-1}(O)})\).
		Since \(\b^{-1}(O)\cong O\), the lemma follows.
	\end{proof}
	
	Starting from \(U\), blow up \(C_i\) for \(i\in I\), in any fixed order,
	using the strict transform of each successive center. Denote the
	composite by \(f \colon V\to U\), the strict transforms of the \(U_i\) by
	\(B_i\), and the final exceptional divisors by \(J_i\), \(i\in I\).
	Put \(B=\sum_{i=1}^{s}B_i\) and
	\(g=\o{\mu}_W \circ f\colon V\to S\).
	
	\begin{lem}\label{/klt/bnd/bl}
		The variety \(V\) is smooth and projective over \(S\), and
		\begin{itemize}
			\item[(a)] the divisor
			\(B+\sum_{i\in I}J_i\) has simple normal crossings
			\item[(b)] \(f^\ast U_i =
			\begin{cases} B_i+J_i, & i\in I,\\ B_i, & i\notin I,\end{cases}\)
			\item[(c)] \(K_V+B \sim 0\)
			\item[(d)] \(V\setminus\Supp B  \cong T^*W^\circ\)
			\item[(e)] Every irreducible component of a nonempty intersection of the \(B_i\)
			dominates \(S\) under \(g\).
		\end{itemize}
	\end{lem}
	
	\begin{proof}
		In local normal crossings (\'etale) coordinates \(t_1,\ldots,t_n\) on \(W\),
		suppose the components through the point are given by
		\(t_1 \ldots t_\ell=0\). Use coordinates
		\(u_i\) for the coefficient at \(\f{dt_i}{t_i}\), \(i \mr \ell\), and ordinary fiber
		coordinates for the remaining differentials. The center \(C_i\) is locally
		given by \(\{t_i = u_i = 0\}\). For distinct indices $i$ and $j$, the centers
		$C_i$ and $C_j$ are defined by disjoint pairs of
		coordinates. Thus the blowup of $C_i$ is, in this
		local model, obtained by blowing up the origin
		in the $(t_i,u_i)$-plane and leaving all other
		coordinates unchanged. It follows that the strict transform of $C_j$
		is still defined by $t_j=u_j=0$. Repeating this
		argument proves that all successive blowup centers
		are smooth of codimension two.
		
		For \(i\in I\), the two charts of its blowup and their divisors are
		\[
		\begin{array}{c|c|c}
			\text{coordinates} &J_i&B_i\\ \hline
			(t_i, \f{u_i}{t_i}) &t_i=0&\text{absent}\\
			(\f{t_i}{u_i}, u_i) &u_i=0& \f{t_i}{u_i} = 0 .
		\end{array}
		\]
		For \(j\notin I\), \(B_j\) retains the equation \(t_j=0\). These descriptions imply the asserted smoothness, the full normal crossings assertion (a) and the pullback formulas (b). Projectivity follows from projectivity of the blowups and projectivity of the compactified moment map \(\o{\mu}_W\).

		For (c), the tangent sequence of a vector bundle total space gives \(\omega_U=p^\ast(\omega_W\otimes(\det(\mathcal U))^{-1})\), since the relative tangent bundle is \(p^*\mathcal U\). Since $\cU = T_D^\ast W$ and $D$ is an snc divisor, we have $\det \cU = \om_W(D)$, hence \(K_U\sim-\sum_i U_i\) (recall that $D = \sum_i D_i$ and $U_i = p^{-1}(D_i)$). Recall that for the blowup $\pi\colon \t{\cX} \to \cX$ of a smooth variety along a smooth center of codimension
		$r$, with exceptional divisor $E$, one has \(K_{\widetilde \cX}\sim\pi^\ast K_\cX+(r-1)E\). Since every blowup center in our construction is smooth of codimension two, each blowup contributes its exceptional divisor to the relative canonical divisor with coefficient one. Moreover, since different centers are locally defined by independent coordinate pairs $(t_i,u_i)$, no subsequent blowup center is contained in any of the previously created exceptional divisors. Hence the pullback of each such exceptional divisor under the subsequent blowups coincides with its strict transform. Applying the canonical divisor formula inductively, we obtain \(K_V\sim f^\ast K_U+\sum_{i\in I}J_i\). Consequently, \(K_V \sim -\sum_{i=1}^{s}f^\ast U_i+\sum_{i\in I} J_i =-\sum_{i=1}^{s}B_i =-B,\)
		which proves (c).
		
		Removing the \(B_j\) with \(j\notin I\) restricts the base to \(W^\circ\). Removing \(B_i\) for \(i\in I\) selects the first chart in each blowing-up coordinate pair as above. On this chart the coordinate \(\f{u_i}{t_i}\) is precisely the coefficient of the ordinary form \(dt_i\). To see that the local identifications glue, consider the ordinary-to-logarithmic cotangent bundle morphism $\io_W |_{T^\ast W^\circ} \colon T^\ast W^\circ \to U$. Locally, the ideal of $C_i$ is $(t_i, u_i)$, and the morphism $\io_W$ is given by $u_i = t_i v_i$, where $v_i$ is the coefficient at $d t_i$ in $T^\ast W^\circ$. Hence \(\mathcal I_{C_i}\mathcal O_{T^*W^\circ} =(t_i,t_iv_i)=(t_i)\), which is an invertible ideal. By the universal property of the blowup, see \cite[Lemma~0806]{stacks}, the morphism $\io_W$ therefore
		admits a unique lift to the blowup along $C_i$. Since the remaining centers are locally defined by independent coordinate pairs, the same argument applies at every subsequent blowup. We thus obtain a global morphism \(T^\ast W^\circ \to V\). 
		The local chart descriptions show that this morphism
		is an open immersion with image \(V\sm\Supp B\).
		Consequently, \(T^\ast W^\circ\cong V\sm\Supp B\),
		which proves (d).
		
		It remains to prove (e).
		Fix a nonempty intersection of the \(B_i\) with index
		set \(K\), and let \(T\) be one of its irreducible
		components.
		Since \(B+\sum_{i\in I}J_i\) is a simple normal
		crossing divisor, \(T\) is not contained in any \(J_i\).
		Consequently, \(T\sm\bigcup_{i\in I}J_i\) is a dense
		open subset of \(T\).
		Away from the exceptional divisors, \(f\) induces
		an isomorphism onto \(U\sm\bigcup_{i\in I}C_i\).
		Thus a dense open subset of \(T\) is identified
		with a dense open subset of an irreducible component
		of \(\bigcap_{i\in K}U_i\).
		Such a component is of the form \(p^{-1}(Z)\), where \(Z\)
		is an irreducible component of
		\(\bigcap_{i\in K}D_i\).
		By Lemma~\ref{/klt/model/images}, \(p^{-1}(Z)\)
		dominates \(S\) under \(\o{\mu}_W\).
		Hence \(T\) dominates \(S\) under \(g=\o{\mu}_W \circ f\),
		which proves (e).
	\end{proof}
	
	
	\subsection{klt boundary} \label{/klt/klt/}
	
	It follows from Lemma \ref{/klt/model/images} that we can choose a nonzero \(q\in\C[S]\) vanishing on \(\bigcup_{i\in I}\o{\mu}_W(C_i)\). With the coefficients from Lemma~\ref{/klt/model/ample}, set
	\begin{equation}\label{eq:P}
		P=\sum_i a_iB_i=(p \circ f)^\ast A-\sum_{i\in I}a_iJ_i .
	\end{equation}
	Over $S_q$, the morphism $f$ is an isomorphism,
	and all divisors $J_i$ are absent. Hence
	\(\cO_V(P)|_{g^{-1}(S_q)}
	\cong
	(p\circ f)^\ast\cO_W(A)|_{g^{-1}(S_q)} \).
	The latter line bundle is very ample relative
	to $S_q$, since $U$ is closed in $W\times S$
	and $A$ is very ample on $W$. In particular, $P$ restricts to a very ample
	divisor on the generic fiber of $g$, and is
	therefore big over $S$ (see \cite[Def.~3.1.1(7)]{bchm10}).
	
	For every irreducible component \(T\) of every nonempty
	intersection of the boundary divisors \(B_i\), choose
	a point \(t_T\in T\cap g^{-1}(S_q)\).
	Such points exist by Lemma~\ref{/klt/bnd/bl}(e).
	Since \(A\) is very ample and there are only finitely
	many such points, a general member \(A_1\in|A|\)
	avoids all the points \(pf(t_T)\). Write
	\(Q_q= \text{div}(g^\ast q)\) and choose an integer \(c \br \max_i a_i\). Define
	\begin{equation}\label{eq:P1}
		P_1 := (p \circ f)^\ast A_1+cQ_q-\sum_{i\in I}a_iJ_i .
	\end{equation}
	The divisor \(Q_q\) is effective and contains each \(J_i\) with
	coefficient at least one, since \(g(J_i)\subset\o{\mu}_W(C_i)\).
	Consequently \(P_1 \br 0\), and \(P_1 \sim P\) by \eqref{eq:P}. At \(t_T\) the pullback of \(A_1\) is absent and \(q\) is a unit. Thus \(\Supp P_1\) contains none of the components \(T\),
	including the individual \(B_i\).
	
	For an integer \(k>\max_i \{a_i\}\) put
	\begin{equation}\label{eq:boundary}
		\Delta_k=B-\frac1kP+\frac2kP_1 = \sum_i \left (1-\f{a_i}{k} \right ) B_i + \f{2}{k} P_1.
	\end{equation}
	It is effective because \(1-\f{a_i}{k}>0\), and $P_1 \br 0$. By Lemma \ref{/klt/bnd/bl}(c) and \(P_1\sim P\), we have 
	\begin{equation}\label{eq:linear}
		k(K_V+\Delta_k)\sim P .
	\end{equation}
	Consequently, \(K_V+\Delta_k\) is a \(\Q\)-Cartier
	divisor big over \(S\).
	
	\begin{lem} \label{/klt/klt/klt}
		Let \(V\) be a smooth variety and \(B\) a reduced simple normal crossings divisor. Let \(P\) and \(P_1\) be effective Cartier divisors such that \(\operatorname{Supp}P=\operatorname{Supp}B\), and suppose that \(\operatorname{Supp}P_1\) contains no log canonical center of \((V,B)\) (that is, $\Supp P_1$ contains no irreducible component of any nonempty intersection of irreducible components of $B$). Then for every sufficiently small \(\e \in \Q_{>0}\), the pair \((V, \De_\e)\) is klt, where $\De_\e = B-\varepsilon P+2\varepsilon P_1$.
	\end{lem}
	
	For the definition of klt pairs and some related notions see \cite[\S2.3]{km98}. Let us briefly recall the main points of the definition. For a prime divisor \(\Th\) on a smooth birational model \(\rho \colon \widetilde V\to V\), choosing compatible canonical divisors on \(V\) and
	\(\t{V}\), one defines the \emph{discrepancy} of $\Th$ with respect to $(V, \De)$ as follows: $a(\Th, V, \De) = \ord_\Th(K_{\t{V}} - \rho^\ast (K_V + \De))$, see \cite[Def.~2.25, Notation 2.26]{km98}. The \emph{discrepancy} of the pair $(V, \De)$ is defined as $\discrep(V, \De) := \inf_E \{a(\Th, V, \De) : \text{$\Th$ is an exceptional divisor over $V$}\}$, see \cite[Def.~2.28]{km98}. Then the pair $(V, \De)$ is called \emph{Kawamata log terminal (klt)} if $\discrep(V, \De) > -1$ and $\lfloor \De \rfloor \mr 0$, see \cite[Def.~2.34]{km98}. The latter means that if we write $\De = \sum_i c_i D_i$ for some pairwise distinct prime divisors $D_i$, then $c_i < 1$ for any $i$. Equivalently, one can say that $a(\Th, V, \De) > -1$ for \emph{any} divisor $\Th$ (not necessarily exceptional). Since \(\Supp P=\Supp B\) and \(\Supp P_1\)
	contains none of the components of \(B\), for all
	sufficiently small \(\e>0\) we have
	\(\De_\e \br 0\) and \(\lfloor\De_\e\rfloor=0\). 
	
	\begin{proof}
		For sufficiently small $\e>0$, all coefficients of
		$\De_\e$ lie in $[0,1)$. Choose a log resolution $\rho \colon \t{V} \to V$
		of $(V,B+\Supp P_1)$ such that the strict transform
		of $B+\Supp P_1$ is smooth
		(see \cite[Cor.~2.32(2)]{km98}).
		For any $\rho$-exceptional prime divisor $\Th$,
		by \cite[Notation 2.26]{km98} we have
		\[
		a(\Th,V,\De_\e)
		=
		a(\Th,V,B)
		+\e\bigl(
		\ord_\Th(\rho^\ast P)
		-2\ord_\Th(\rho^\ast P_1)
		\bigr).
		\]
		Since $(V,B)$ is log canonical
		by \cite[Cor.~2.31(3)]{km98},
		we have $a(\Th,V,B)\br -1$.
		
		If $a(\Th,V,B)>-1$, then
		$a(\Th,V,\De_\e)>-1$ for sufficiently small $\e>0$.
		Otherwise, the center of $\Th$ on $V$ is a log
		canonical center of $(V,B)$ and hence, by assumption,
		is contained in $\Supp P$ but not in $\Supp P_1$.
		Therefore
		\(
		\ord_\Th(\rho^\ast P)>0,
		\ord_\Th(\rho^\ast P_1)=0,
		\)
		so that $a(\Th,V,\De_\e)>-1$ for every $\e>0$.
		
		Since $\rho$ has only finitely many exceptional
		prime divisors, all the required inequalities hold
		simultaneously for every sufficiently small
		$\e\in\Q_{>0}$.
		Thus $(V,\De_\e)$ is klt by
		\cite[Cor.~2.32(2)]{km98}.
	\end{proof}

	Lemma~\ref{/klt/klt/klt} is applicable to our situation.
	Fix a sufficiently large integer \(k\) such that
	\((V,\De_k)\) is klt.
	Then \(K_V+\De_k\) is a \(\Q\)-Cartier divisor big
	over \(S\), and \(k(K_V+\De_k)\sim P\).
	
	\subsection{Relative log canonical model} \label{/klt/lcm/}
	
	In this subsection, by a slight abuse of notation,
	let \(g\colon V\to S\) be a projective morphism
	of normal quasi-projective varieties, and let
	\((V,\De)\) be a klt pair with an effective rational
	divisor \(\De\) such that \(K_V+\De\) is
	\(\Q\)-Cartier and big over \(S\).
	Later in \S\ref{/klt/pf/} we will apply these generalities to $(V, \De_k)$ and $S$ constructed in \S\ref{/klt/klt/}. It follows from \cite[Theorem~1.2(2)--(3)]{bchm10} that the \(\cO_S\)-algebra
	\[
	\fR(g,\De)=\bigoplus_{m\geq0}
	g_\ast\cO_V(\lfloor m(K_V+\De)\rfloor)
	\]
	is finitely generated and that the pair \((V,\De)\)
	admits a \emph{log canonical model} over \(S\). 
	
	Denote the log canonical model of \((V,\De)\) over
	\(S\) by \(V'\) and the corresponding birational
	contraction by \(\phi\colon V\dasharrow V'\).
	By \cite[Def.~3.6.6]{bchm10}, \(\phi\) is an \emph{ample
	model} of \(K_V+\De\) over \(S\), see \cite[Def.~3.6.4]{bchm10}.
	In particular, \(V'\) is normal and projective over \(S\).
	It follows from \cite[Lemma~3.6.5(4)]{bchm10}
	that \(\phi\) is also a \emph{semiample model}
	of \(K_V+\De\) over \(S\) and that
	\(D':=\phi_\ast(K_V+\De)\) is an
	\(\R\)-Cartier divisor ample over \(S\).
	
	Since \(D'\) has rational coefficients, it is in fact
	\(\Q\)-Cartier. Indeed, writing \(D'\) as a finite real linear
	combination of Cartier divisors and comparing the
	coefficients of prime divisors, we obtain a system
	of linear equations over \(\Q\).
	Since this system has a real solution, it also has
	a rational solution. 
	
	Since \(\phi\) is a semiample model of
	\(K_V+\De\) over \(S\), \(\phi\) is
	\((K_V+\De)\)-\emph{non-positive}.
	Thus, by \cite[Def.~3.6.1]{bchm10}, we may choose
	a common smooth resolution
	\(\pi\colon Y\to V\), \(\pi'\colon Y\to V'\)
	such that \(\pi^\ast(K_V+\De)=(\pi')^\ast D'+\Th\),
	where \(\Th\) is an effective
	\(\pi'\)-exceptional divisor, which necessarily
	has rational coefficients.
	Set \(\De'=\phi_\ast\De\).
	Choosing compatible canonical Weil divisors on
	\(Y\), \(V\) and \(V'\), we have
	\(\phi_\ast K_V=K_{V'}\), since \(\phi\) is a
	birational contraction.
	Consequently, \(D'=K_{V'}+\De'\).
	
	Denote the structure morphisms by
	\(g'\colon V'\to S\) and \(h\colon Y\to S\).
	We have \(g\circ\pi=h=g'\circ\pi'\).
	
	\begin{lem} \label{/klt/model} \text{}
		(1) We have \(V'\cong\ul{\Proj}_S(\fR(g,\De))\) over \(S\).
		
		(2) The pair $(V', \De')$ is klt.
	\end{lem}

	\begin{proof}
		(1) Choose a sufficiently divisible positive integer
		\(r\) such that \(D_r:=r(K_V+\De)\),
		\(D_r':=r(K_{V'}+\De')\) and \(r\Th\) are Cartier.
		Denote by \(\fR_r(g,\De)\) and
		\(\fR_r(g',\De')\) the corresponding \(r\)-th
		Veronese subalgebras.
		Since \(D_r'\) is ample over \(S\), we have
		\(V'\cong\ul{\Proj}_S(\fR_r(g',\De'))\).
		Moreover, passing to a Veronese subalgebra does not
		change the relative Proj.
		Thus it suffices to establish an isomorphism
		\(\fR_r(g,\De)\cong\fR_r(g',\De')\).
		For every \(m\geq0\), the projection formula and the fact that
		$\pi_\ast \cO_Y = \cO_V$ give \(h_\ast\cO_Y(m\pi^\ast D_r)
		= g_\ast \pi_\ast\cO_Y(m\pi^\ast D_r)
		=g_\ast\cO_V(mD_r)\).
		On the other hand, using the equality
		\(\pi^\ast D_r=(\pi')^\ast D_r'+r\Th\)
		and the projection formula, we obtain
		\[
		\begin{aligned}
			h_\ast\cO_Y(m\pi^\ast D_r)
			&=g'_\ast(\pi')_\ast
			\cO_Y(m(\pi')^\ast D_r'+mr\Th)\\
			&=g'_\ast\bigl(
			\cO_{V'}(mD_r')\otimes
			(\pi')_\ast\cO_Y(mr\Th)\bigr)\\
			&=g'_\ast\cO_{V'}(mD_r'),
		\end{aligned}
		\]
		where the last equality follows from effectivity
		and \(\pi'\)-exceptionality of \(\Th\) and
		normality of \(V'\). Indeed, a rational function representing a local
		section of $\cO_Y(mr\Th)$ can have poles only
		along $\pi'$-exceptional divisors.
		It therefore has no poles at codimension-one
		points of $V'$, and normality of $V'$ implies
		that it is regular.
		The reverse inclusion follows from $\Th\br0$.
		
		These identifications are compatible with
		multiplication, since they are induced by
		the natural identifications inside the common
		rational function field. Consequently,
		\(\fR_r(g,\De)\cong\fR_r(g',\De')\), and hence
		\(V'\cong\ul{\Proj}_S(\fR(g,\De))\).
		
		\medskip
		
		(2) The divisor \(\De'=\phi_\ast\De\) is effective,
		and \(K_{V'}+\De'\) is \(\Q\)-Cartier. Let \(E\) be any prime divisor over \(V'\).
		Choose a projective birational morphism
		\(\rho\colon Z\to Y\) with \(Z\) smooth,
		such that \(E\) appears as a prime divisor on \(Z\).
		Pulling back the equality
		\(\pi^\ast(K_V+\De)
		=(\pi')^\ast(K_{V'}+\De')+\Th\)
		to \(Z\), we obtain \((\pi\circ\rho)^\ast(K_V+\De)
		=(\pi'\circ\rho)^\ast(K_{V'}+\De')
		+\rho^\ast\Th\).
		It follows directly from the definition of
		discrepancies that \(a(E,V',\De')
		=a(E,V,\De)+\ord_E(\rho^\ast\Th)\).
		Since \(\Th\) is effective and \((V,\De)\) is klt,
		we conclude that
		\(a(E,V',\De') \br a(E,V,\De)>-1\).
		Hence \((V',\De')\) is klt.
	\end{proof}
	
	\subsection{Proof of Theorem \ref{/intr/thm:main}} \label{/klt/pf/}
	
	We apply the results of \S\ref{/klt/lcm/}
	to \(g\colon V\to S\) and \(\De_k\).
	Since \(S\) is affine, the \(\C[S]\)-algebra
	\[
	\bigoplus_{m\geq0}
	\Ga(V,\cO_V(\lfloor m(K_V+\De_k)\rfloor))
	\]
	is finitely generated.
	It follows from \cite[Prop.~1.1.2.4]{adhl15}
	that its \(k\)-th Veronese subalgebra is
	finitely generated over \(\C[S]\). By construction,
	\(k(K_V+\De_k)=k(K_V+B)-P+2P_1\)
	is an integral Cartier divisor linearly equivalent
	to $P$. Consequently, for every $m\br0$,
	\( \lfloor mk(K_V+\De_k)\rfloor
	=mk(K_V+\De_k)\).
	Choosing an isomorphism
	$\cO_V(k(K_V+\De_k))\cong\cO_V(P)$
	and taking its tensor powers gives an isomorphism
	of graded $\C[S]$-algebras between the $k$-th
	Veronese subalgebra and
	\( \cA=\bigoplus_{m\br0}H^0(V,\cO_V(mP))\).
	Since \(\C[S]\) is finitely generated over \(\C\),
	so is \(\cA\). Denote by \(V'\) the log canonical model of
	\((V,\De_k)\) over \(S\).
	By Lemma~\ref{/klt/model}(1) and the invariance
	of the relative Proj under passage to a Veronese
	subalgebra, we have
	\(V'\cong\Proj\cA\).
	Moreover, by Lemma~\ref{/klt/model}(2),
	\((V',\De_k')\) is a klt pair.
	
	Since \(\Supp P=\Supp B\), it follows from
	Lemmas~\ref{/klt/bnd/X->W}
	and \ref{/klt/bnd/bl}(d) that
	\(R\cong\Ga(T^\ast W^\circ,\cO_{T^\ast W^\circ})
	\cong\Ga(V\sm\Supp P,\cO_V)\). 
	Let \(s_P\in\mathcal A_1\) be the canonical section with zero divisor
	\(P\). Then \(D_+(s_P)\subset V'\) is an affine chart in $V'$, it
	has coordinate ring \((\mathcal A[s_P^{-1}])_0\). The evaluation
	\[
	\frac{\sigma}{s_P^j}\longmapsto
	\left.\frac{\sigma}{s_P^j}\right|_{V\setminus\Supp P}
	\]
	identifies this ring with \(\Gamma(V\setminus\Supp P,\cO)\).
	It is injective by density. For surjectivity, let \(h\) be a non-zero regular
	function on \(V\sm\Supp P\). Since the poles of $h$ are supported
	on $\Supp P$, for sufficiently large $j$ we have
	$\operatorname{div}(h)+jP\br 0$. 
	Consequently, $h$ determines a section
	$\sigma\in H^0(V,\cO_V(jP))$ such that
	$h=\sigma s_P^{-j}$ on $V\sm\Supp P$. It follows that $\Ga(V \sm \Supp P, \cO_V) \cong (\mathcal A[s_P^{-1}])_0$. Thus we have
	\(M\cong D_+(s_P)\subset V'\).
	Since \(V'\) is a normal variety of finite type
	over \(\C\), so is its affine open subset \(M\).
	In particular, \(R\) is a finitely generated
	normal \(\C\)-algebra.
	
	Recall that \((V',\De_k')\) is a klt pair.
	Restricting \(\De_k'\) to \(M\), we obtain
	an effective \(\Q\)-divisor
	\(\De_M:=\De_k'|_M\) such that
	\((M,\De_M)\) is klt.
	Together with the birationality established
	in \S\ref{/klt/bir/}, this completes the proof
	of Theorem~\ref{/intr/thm:main}. 

	
	\section{Symplectic geometry} \label{/symp/}

	
	\subsection{Reflexive differentials and their pull-backs} \label{/symp/refl/}
	
	Let \(\cX\) be a normal irreducible variety. Besides the
	sheaves of K\"ahler differentials \(\Om_\cX^p\), one can
	consider the sheaves of \emph{reflexive differentials}
	\(\Om_\cX^{[p]} := (\Om_\cX^p)^{\ast\ast}\),
	see \cite[\S1.1]{keb13}. Equivalently, one has
	\(\Om_\cX^{[p]} = \io_\ast\Om_{\cX_\reg}^p\),
	where \(\io\colon\cX_\reg\inj\cX\) is the inclusion of
	the regular locus. Thus a global reflexive differential
	\(p\)-form on \(\cX\) is equivalently a regular differential
	\(p\)-form on \(\cX_\reg\). Unlike K\"ahler differentials, reflexive differentials
	do not in general admit functorial pull-backs along
	arbitrary morphisms of normal varieties. However,
	such pull-backs exist in the category of \emph{klt base spaces}.
	
	Following \cite[Definition~5.1]{keb13}, a normal
	irreducible variety \(\cX\) is called a
	\emph{klt base space} if there exists an effective
	\(\Q\)-divisor \(\Delta\) on \(\cX\) such that
	\((\cX,\Delta)\) is a klt pair. Morphisms between
	klt base spaces are simply morphisms of the
	underlying varieties. For every \(p\geq 1\), Kebekus constructs a
	contravariant functor \(\rd_\refl\) from the category
	of klt base spaces to the category of \(\C\)-vector
	spaces, given on objects by
	\(\rd_\refl(\cX) = H^0(\cX,\Om_\cX^{[p]})\),
	see \cite[Theorem~5.2]{keb13}. Here and below we
	suppress the dependence of \(\rd_\refl\) on \(p\)
	from the notation. For a morphism \(f\colon\cZ\to\cX\) of klt base
	spaces, the induced pull-back map is denoted by \(\rd_\refl f\colon
	H^0(\cX,\Om_\cX^{[p]})
	\longrightarrow
	H^0(\cZ,\Om_\cZ^{[p]})\). For composable morphisms
	\(g\colon\cW\to\cZ\) and \(f\colon\cZ\to\cX\)
	of klt base spaces, one has
	\(\rd_\refl(f\circ g)
	= \rd_\refl g\circ\rd_\refl f\). Moreover, setting
	\(\cZ^\circ := \cZ_\reg\cap f^{-1}(\cX_\reg)\),
	one has \(\bigl((\rd_\refl f)(\a)\bigr)|_{\cZ^\circ}
	= (f|_{\cZ^\circ})^\ast(\a|_{\cX_\reg})\) 
	for every \(\a\in H^0(\cX,\Om_\cX^{[p]})\),
	where the right-hand side is the usual pull-back
	of K\"ahler differentials along the morphism
	\(f|_{\cZ^\circ}\colon\cZ^\circ\to\cX_\reg\). 
	In particular, if \(\cZ^\circ\ne\varnothing\),
	then this compatibility uniquely determines
	\(\rd_\refl f\), since \(\cZ^\circ\) is dense in
	\(\cZ\). If both \(\cX\) and \(\cZ\) are smooth,
	the reflexive pull-back coincides with the
	usual pull-back of K\"ahler differentials.
	
	The essential feature of this construction is that
	the reflexive pull-back is defined even when the
	image of \(f\) is entirely contained in the singular
	locus of \(\cX\), in which case the compatibility
	with the usual pull-back on the regular loci
	does not determine it.
	
	
	\subsection{Reflexive symplectic 2-form on $M$} \label{/symp/form/}
	
	Recall the natural birational affinization morphism
	\(\a\colon T^\ast X\to M\). Let \(\om_X\) be the canonical
	symplectic \(2\)-form on \(T^\ast X\). Since \(\a\) is
	birational, the identification
	\(\C(M)\cong\C(T^\ast X)\) determines a unique rational
	\(2\)-form \(\om_M\in\Om^2_{\C(M)/\C}\) such that
	\(\a^\ast\om_M=\om_X\) as rational differential forms.
	Our first goal is to show that \(\om_M\) is regular
	and non-degenerate on \(M_\reg\). Recall that \(M\)
	is normal and irreducible, hence
	\(\codim_M(M\sm M_\reg)\geq 2\).
	
	\begin{lem}  \label{/symp/form/surj_div}
		For any prime divisor $D$ of $M$ with generic point $\eta$, there exists a prime divisor $\t{D}$ on $T^\ast X$ with a generic point $\t{\eta}$ such that $\a(\t{\eta}) = \eta$. Moreover, the induced homomorphism \(\cO_{M,\eta}\to\cO_{T^\ast X,\t{\eta}}\) is an isomorphism.
	\end{lem}
	
	\begin{proof}
		Set \(Y=T^\ast X\) and let \(\eta\) be the generic
		point of a prime divisor \(D\subset M\).
		Since \(M\) is normal,
		\(A=\cO_{M,\eta}\) is a discrete valuation ring.
		Set \(Y_A=Y\times_M\Spec A\).
		Since \(A\) is a localization of \(R\), flat base
		change for global sections, see
		\cite[Lemma 02KH]{stacks}, gives \(\Gamma(Y_A,\cO_{Y_A})
		\cong\Gamma(Y,\cO_Y)\otimes_R A=A\).
		
		Let \(t\) be a uniformizer of \(A\).
		If the closed fiber of \(Y_A\to\Spec A\) were empty,
		then \(t\) would be invertible on \(Y_A\), implying
		\(t^{-1}\in\Gamma(Y_A,\cO_{Y_A})=A\),
		a contradiction.
		Consequently, there exists a point
		\(\t{\eta}\in Y\) such that \(\a(\t{\eta})=\eta\).
		
		Since \(\a\) is birational, we obtain a local inclusion
		\(A\subseteq\cO_{Y,\t{\eta}}
		\subseteq\C(Y)=\C(M)=\operatorname{Frac}(A)\). 
		If
		$b\in\cO_{Y,\t{\eta}}\sm A$, then
		$b=t^{-r}u$ for some $r\br1$ and $u\in A^\times$.
		Consequently, \(t^{-1}=t^{r-1}u^{-1}b
		\in\cO_{Y,\t{\eta}}\),
		which is impossible. 
		Thus \(\cO_{Y,\t{\eta}}=A\).
		In particular, \(\dim\cO_{Y,\t{\eta}}=1\), so
		\(\t{\eta}\) is the generic point of a prime
		divisor \(\t{D}\) on \(Y\).
	\end{proof}
	
	\begin{lem} \label{/symp/form/reg_om}
		The form \(\omega_M\) is regular and symplectic on \(M_{\reg}\), and $K_M \sim 0$. In particular, $K_M$ is Cartier.
	\end{lem}	
	
	\begin{proof}
		Let us first prove that \(\om_M\) is regular on
		\(M_\reg\). Take an affine open subset
		\(O=\Spec B\sb M_\reg\) on which
		\(\Om_{M_\reg}^2\) is free with basis
		\(e_1,\ld,e_N\). Then one can write
		\(\om_M=\sum_{i=1}^N f_i e_i\), where
		\(f_i\in\operatorname{Frac}(B)\).
		
		Let \(\fp\) be a prime ideal of \(B\) of height
		one, and let \(\eta\) be the corresponding point
		of \(O\). By Lemma~\ref{/symp/form/surj_div},
		there exists a codimension-one point
		\(\t{\eta}\in T^\ast X\) such that
		\(\a(\t{\eta})=\eta\) and the induced homomorphism
		\(B_\fp\to\cO_{T^\ast X,\t{\eta}}\) is an
		isomorphism. Consequently, the induced homomorphism
		\(\Om^2_{B_\fp/\C}
		\longrightarrow
		\Om^2_{\cO_{T^\ast X,\t{\eta}}/\C} \)
		is an isomorphism as well.
		Since \(\a^\ast\om_M=\om_X\) is regular on
		\(T^\ast X\), it follows that \(f_i\in B_\fp\)
		for every \(i\). By normality of \(B\), we have
		\(B=\bigcap_{\operatorname{ht}(\fp)=1}B_\fp\),
		so \(f_i\in B\) for every \(i\).
		Thus \(\om_M\) is regular on \(O\).
		Since \(M_\reg\) admits a covering by such affine
		open subsets, \(\om_M\) is regular on \(M_\reg\).
		
		Since \(\om_X\) is closed and \(\a\) is birational,
		we have \(d\om_M=0\) as a rational differential
		form. As \(d\om_M\) is regular on \(M_\reg\),
		it follows that \(d\om_M=0\) on \(M_\reg\).
		
		Set \(n=\dim X\) and consider the regular
		top-degree form
		\(\om_M^n\in H^0(M_\reg,\Om_{M_\reg}^{2n})\).
		Since \(\a^\ast\om_M^n=\om_X^n\), the form
		\(\om_M^n\) is generically nonzero.
		Moreover, for every codimension-one point
		\(\eta\in M\), Lemma~\ref{/symp/form/surj_div}
		provides a codimension-one point
		\(\t{\eta}\in T^\ast X\) such that the induced
		isomorphism of local rings identifies
		\(\om_M^n\) with \(\om_X^n\) in the corresponding
		modules of top-degree differentials.
		Since \(\om_X^n\) generates the latter module,
		the form \(\om_M^n\) does not vanish at \(\eta\). 
		The zero locus of a nonzero regular section of a
		line bundle on a smooth irreducible variety is
		either empty or of pure codimension one.
		Consequently, \(\om_M^n\) is nowhere vanishing
		on \(M_\reg\), and hence \(\om_M\) is
		non-degenerate there.
		
		Finally, since \(M\) is normal and \(\om_M^n\)
		is nowhere vanishing on \(M_\reg\), the canonical
		Weil divisor determined by \(\om_M^n\) is zero.
		Therefore \(K_M\sim 0\), and in particular
		\(K_M\) is Cartier.
	\end{proof}	
	
	\begin{rem}
		The restriction
		\(
		\a^{-1}(M_\reg)\longrightarrow M_\reg
		\)
		is an open immersion. Indeed, the equality
		$\a^\ast\om_M=\om_X$ holds on $\a^{-1}(M_\reg)$.
		Since both symplectic forms are non-degenerate,
		the differential of $\a$ is an isomorphism
		at every point of this inverse image.
		Thus the restriction is \'etale, hence quasi-finite.
		Being a separated birational morphism to a normal variety,
		it is an open immersion by Zariski's main theorem
		\cite[Tag~05K0]{stacks}.
	\end{rem}
	
	\begin{cor} \label{/symp/form/M-klt}
		The variety \(M\) has klt singularities.
	\end{cor}
	
	\begin{proof}
		By Theorem~\ref{/intr/thm:main}, there exists an
		effective \(\Q\)-divisor \(\De_M\) on \(M\) such
		that \((M,\De_M)\) is klt. In particular,
		\(K_M+\De_M\) is \(\Q\)-Cartier.
		On the other hand, by
		Lemma~\ref{/symp/form/reg_om}, the divisor \(K_M\)
		is Cartier. Consequently, \(\De_M\) is
		\(\Q\)-Cartier. Since removing an effective
		\(\Q\)-Cartier boundary does not decrease log
		discrepancies, see \cite[Lemma~2.27]{km98},
		the pair \((M,0)\) is klt.
	\end{proof}
	
	\begin{rem}
		The proofs of Lemmas~\ref{/symp/form/surj_div}
		and~\ref{/symp/form/reg_om} do not use any specific
		properties of equivariant compactifications.
		More generally, if \(Y\) is a smooth irreducible
		symplectic variety whose affinization \(M\) is
		of finite type and the affinization morphism
		\(Y\to M\) is birational, then the symplectic
		form on \(Y\) induces a symplectic form on
		\(M_\reg\), and \(K_M\sim 0\).
	\end{rem}
	
	
	\subsection{Proof of Theorem \ref{/intr/thm:symp_sing}} \label{/symp/symp_sing/}
	
	By Lemma~\ref{/symp/form/reg_om}, the form \(\om_M\)
	is symplectic on \(M_\reg\) and can be regarded as a
	global reflexive \(2\)-form on \(M\).
	By Corollary~\ref{/symp/form/M-klt}, the variety \(M\)
	has klt singularities. Let \(\rho\colon\t{M}\to M\)
	be any resolution of singularities.
	The extension theorem for reflexive differentials
	\cite[Theorem~1.1]{keb13} implies that the usual
	pull-back of \(\om_M|_{M_\reg}\) to
	\(\rho^{-1}(M_\reg)\) extends to a regular \(2\)-form
	on \(\t{M}\).
	Thus \(M\) has symplectic singularities in the sense
	of \cite[Def.~1.1]{bea00}.
	
	\begin{rem} \label{/symp/symp_sing/rem_gen}
		The above argument illustrates a general consequence
		of the extension theorem for reflexive differentials:
		a normal irreducible klt variety admitting a symplectic
		form on its regular locus has symplectic singularities.
		In fact, by a theorem of Namikawa
		\cite[Theorem~6]{nam01}, a normal variety has
		symplectic singularities if and only if it has
		rational Gorenstein singularities and admits a symplectic
		form on its regular locus. The Gorenstein condition is redundant here:
		rational singularities are Cohen--Macaulay,
		while the existence of a symplectic form on the
		regular locus implies that the canonical divisor
		is linearly equivalent to zero, and a normal
		Cohen--Macaulay variety with Cartier canonical
		divisor is Gorenstein
		(see \cite[Tag~0BFQ]{stacks}).
	\end{rem}
	
	
	\subsection{Symplectic forms on symplectic leaves} \label{/symp/leaf/}
	
	Let \(\cM\) be a variety with symplectic singularities,
	see \cite[Def.~1.1]{bea00}. In particular, \(\cM\)
	is normal and is equipped with a symplectic form
	\(\om_\cM\) on \(\cM_\reg\), so \(K_\cM\sim 0\).
	As explained in \cite[\S2.1]{kal06}, \(\cM\) is a
	Poisson variety. It follows from
	\cite[Prop.~1.3]{bea00} that \(\cM\) has rational
	Gorenstein singularities. Thus, by
	\cite[Cor.~5.24]{km98}, \(\cM\) has canonical
	(and hence klt) singularities.
	
	According to \cite[Theorem~2.3]{kal06}, \(\cM\)
	admits a finite stratification
	\(\cM=\bigsqcup_i S_i\) into smooth connected
	locally closed subvarieties, called
	\emph{symplectic leaves}, such that each
	\(\overline{S_i}\sb\cM\) is a closed Poisson
	subvariety. The induced Poisson structure on
	\(\overline{S_i}\) is non-degenerate on its open
	subset \(S_i\), and hence determines a symplectic
	form \(\om_{S_i}\) on \(S_i\).
	See \cite[\S1]{kal06} for the definition of a
	\emph{Poisson subscheme}; by a Poisson subvariety
	we mean a reduced Poisson subscheme. 
	We regard \(\om_\cM\) as a reflexive \(2\)-form
	on \(\cM\), see \S\ref{/symp/refl/}.
	Denote by \(j_{S_i}\colon S_i\inj\cM\) the
	natural locally closed immersion.
	Since \(\cM\) is klt and \(S_i\) is smooth,
	the reflexive pull-back
	\(\om_{S_i}'=(\rd_\refl j_{S_i})(\om_\cM)\)
	is a regular \(2\)-form on \(S_i\).
	Our goal is to show that these two constructions
	of differential forms on \(S_i\) coincide.
	
	\begin{lem} \label{/symp/leaf/lem:two_forms}
		We have $\om_{S_i} = \om_{S_i}'$ for every $i$.
	\end{lem}
	
	\begin{proof}
		The assertion can be checked on a dense open
		subset of \(S_i\). Applying the construction in
		the proof of \cite[Theorem~2.5, pp.~14--15]{kal06}
		to the Poisson subvariety \(\overline{S_i}\)
		(after restricting to a suitable affine open
		subset of \(\cM\), which we continue to denote
		by \(\cM\)), we obtain a commutative diagram
		\[
		\begin{tikzcd}
			O' \arrow[r,"\eta"] \arrow[d,"q"']
			& \t{\cM} \arrow[d,"\rho_\cM"] \\
			O \arrow[r,"j_O"']
			& \cM ,
		\end{tikzcd}
		\]
		where \(O\subseteq S_i\) is a dense open subset,
		\(q\) is a surjective \'etale morphism,
		\(\rho_\cM\) is a resolution of singularities,
		and \(j_O\) is the natural immersion.
		After shrinking \(O\) further and replacing
		\(O'\) by an irreducible component dominating
		\(O\), we may assume that \(O'\) is smooth and
		irreducible and that \(q\) is still surjective
		and \'etale. Denote by \(\t{\om}_\cM\) the regular \(2\)-form
		\((\rd_\refl\rho_\cM)(\om_\cM)\) on \(\t{\cM}\).
		By compatibility of reflexive pull-backs with
		ordinary pull-backs, this is precisely the
		regular extension of the usual pull-back of
		\(\om_\cM\) to
		\(\rho_\cM^{-1}(\cM_\reg)\). Note that our \(\cM\) 
		(resp.~$O$) corresponds to \(X\) (resp. $U$) in
		\emph{loc.cit.}, and the form \(\Om_U\)
		constructed in \cite[\S2.3, p.~15, Step~2]{kal06}
		corresponds to \(\om_{S_i}|_O\) in our notation.
		By \cite[Lemma~2.9]{kal06}, we get
		\(q^\ast(\om_{S_i}|_O)=\eta^\ast\t{\om}_\cM\).
		
		On the other hand, by functoriality of reflexive
		pull-backs and their compatibility with ordinary
		pull-backs, we have
		\(\om_{S_i}'|_O=(\rd_\refl j_O)(\om_\cM)\).
		Consequently, \(q^\ast(\om_{S_i}'|_O) = (\rd_\refl q)
		(\rd_\refl j_O)(\om_\cM) = (\rd_\refl(j_O\circ q))(\om_\cM) =
		(\rd_\refl(\rho_\cM\circ\eta))(\om_\cM) = (\rd_\refl\eta)(\t{\om}_\cM) =
		\eta^\ast\t{\om}_\cM\). Here the first and last equalities use the
		compatibility of reflexive pull-backs with
		ordinary pull-backs between smooth varieties. Thus
		\(q^\ast(\om_{S_i}'|_O)=q^\ast(\om_{S_i}|_O)\).
		Since \(q\) is surjective and \'etale, its
		pull-back on differential forms is injective.
		Hence \(\om_{S_i}'|_O=\om_{S_i}|_O\).
		By density of \(O\) in \(S_i\), the desired
		equality holds on all of \(S_i\).
	\end{proof}
	
	
	\subsection{Isotropy of moment-map fibers} \label{/symp/isotr/}
	
	We continue working with \(\cM\) from \S\ref{/symp/leaf/}.
	Assume additionally that \(\cM\) is a Hamiltonian
	\(G\times G\)-variety birationally isomorphic to
	\(T^\ast G\) as a Hamiltonian \(G\times G\)-variety.
	Denote by \(\mu_\cM\colon\cM\to\fg^\ast\op\fg^\ast\) the moment
	map. Fix \(\xi\in (\fg \op \fg)^\ast\) with nonempty fiber, and let
	\(Z\) be an irreducible component of
	\(\mu_\cM^{-1}(\xi)_\red\).
	Since the stratification into symplectic leaves is
	finite and each leaf is locally closed, there is
	a unique leaf $S'$ such that $Z\cap S'$ is dense
	and open in $Z$.
	Let $Z^\circ$ denote the smooth locus of the
	reduced variety $Z\cap S'$.
	
	\begin{prop} \label{/symp/isotr/main}
		\(Z^\circ\) is isotropic in \(S'\).
	\end{prop}

	The rest of this subsection is devoted to the proof of Proposition \ref{/symp/isotr/main}.
	
	\subsubsection{Reduction to a divisorial valuation}
	
	The moment map $\mu_\cM$ is nonconstant, since it is
	birationally identified with the moment map on
	$T^\ast G$ and $\dim G>0$.
	Thus $Z$ is a proper closed subvariety of $\cM$.
	Choose a log resolution $\rho\colon\cN\to\cM$ of the
	defining ideal $\cI_Z$ of $Z$, so that \(\cI_Z\cO_\cN=\cO_\cN(-F)\) for an effective divisor $F$ with simple normal crossings support, see \cite[Theorem 0.2]{km98}. Since $\rho$ is proper and surjective and
	$\Supp F=\rho^{-1}(Z)$ set-theoretically, some irreducible
	component $E$ of $F$ dominates $Z$. By properness,
	$\rho(E)=Z$. Moreover, $E$ is smooth. Denote by \(\rho_E\colon E\to Z\) the restriction
	of \(\rho\) to \(E\). Since \(\cM\) has klt singularities and \(\cN\) is
	smooth, the reflexive pull-back
	\(\om_\cN=(\rd_\refl\rho)(\om_\cM)\)
	is a regular \(2\)-form on \(\cN\).
	
	\begin{lem} \label{/symp/isotr/van}
		The regular 2-form $\om_\cN |_E$ on $E$ vanishes.
	\end{lem}
	
	We first derive Proposition \ref{/symp/isotr/main} from Lemma \ref{/symp/isotr/van}.
	
	\begin{proof}[Proof of Proposition \ref{/symp/isotr/main}]
		By Lemma~\ref{/symp/leaf/lem:two_forms}, we have
		\(\om_{S'}=(\rd_\refl j_{S'})(\om_\cM)\), where
		\(j_{S'}\colon S'\inj\cM\) is the natural immersion.
		By functoriality of reflexive pull-backs and their
		compatibility with ordinary pull-backs, it follows
		that
		\(\om_{S'}|_{Z^\circ}
		=(\rd_\refl j_{Z^\circ})(\om_\cM)\),
		where \(j_{Z^\circ}\colon Z^\circ\inj\cM\)
		is the natural immersion.
		
		Set \(E^\circ=\rho_E^{-1}(Z^\circ)\) and denote by
		\(\rho_{E^\circ}\colon E^\circ\to Z^\circ\)
		the restriction of \(\rho_E\).
		Since \(\rho_{E^\circ}\) is a dominant morphism
		between smooth varieties over \(\C\), its pull-back
		on regular differential forms is injective by
		generic smoothness.
		
		Denote by \(j_{E^\circ}\colon E^\circ\inj\cN\)
		the natural immersion. Since
		\(j_{Z^\circ}\circ\rho_{E^\circ}
		=\rho\circ j_{E^\circ}\), functoriality of
		reflexive pull-backs gives \(\rho_{E^\circ}^\ast(\om_{S'}|_{Z^\circ}) = 
		(\rd_\refl(j_{Z^\circ}\circ\rho_{E^\circ}))
		(\om_\cM) = (\rd_\refl(\rho\circ j_{E^\circ}))(\om_\cM) =
		(\rd_\refl j_{E^\circ})(\om_\cN) = \om_\cN|_{E^\circ}\).
		By Lemma~\ref{/symp/isotr/van}, the latter form
		vanishes. By injectivity of
		\(\rho_{E^\circ}^\ast\), we obtain
		\(\om_{S'}|_{Z^\circ}=0\), as desired. 
	\end{proof}
	
	It remains to prove Lemma \ref{/symp/isotr/van}.  Recall the infinitesimally faithful representation $\varrho \colon G \to \GL(\cV)$ and the non-degenerate invariant symmetric bilinear form $\kappa$ on $\fg$
	constructed in \S\ref{/klt/red-ss-tor/}. First, we perform an explicit computation on $T^\ast G$.
	
	\subsubsection{The Liouville form on $T^\ast G$}
	
	Recall the left trivialization \(T^\ast G\cong G\times\fg^\ast\),
	under which \((u,\xi)\in G\times\fg^\ast\) corresponds
	to the covector \((d_uL_{u^{-1}})^\ast\xi\in T_u^\ast G\).
	Using \(\kappa\), we identify \(\fg^\ast\) with \(\fg\)
	and obtain coordinates \((u,x)\) on \(T^\ast G\). 
	Denote by \(u^{-1}du\) the left Maurer--Cartan form
	on \(G\). Recall that the canonical symplectic form
	is given by \(\om=-d\te\), where \(\te\) is the
	Liouville form.
	
	\begin{lem} \label{/symp/isotr/T*G}
		We have \(\te=\kappa(x,u^{-1}du)\) and hence
		\(\om=-d\kappa(x,u^{-1}du)\).
	\end{lem}
	
	\begin{proof}
		Using left translation, identify
		\(T_{(u,x)}(G\times\fg)\) with \(\fg\op\fg\),
		so that \((y_1,y_2)\) corresponds to
		\((d_eL_u(y_1),y_2)\).
		By the definition of the Liouville form,
		\(\te_{(u,x)}(y_1,y_2)=\kappa(x,y_1)\).
		On the other hand, by the definition of the
		Maurer--Cartan form,
		\((u^{-1}du)(d_eL_u(y_1))=y_1\).
		The assertion follows.
	\end{proof}
	
	\subsubsection{A matrix computation over a discrete valuation ring}
	
	Let \(\eta_E\) be the generic point of \(E\) and set
	\(\cR=\cO_{\cN,\eta_E}\). Since \(E\) is a prime divisor on the smooth variety
	\(\cN\), the ring \(\cR\) is a DVR.
	Set \(\F=\C(\cM)=\C(T^\ast G)=\C(\cN)=\Frac(\cR)\)
	and \(\k=\C(E)\), the residue field of \(\cR\).
	We also set \(\mu_\cN=\mu_\cM\circ\rho\).
	Recall that we identify \(\fg^\ast\oplus\fg^\ast\)
	with \(\fg\oplus\fg\) via the signed bilinear form
	\(\kappa\oplus(-\kappa)\), see
	\S\ref{/klt/red-ss-tor/}.
	Under the identification of function fields induced
	by the birational isomorphism between \(\cM\) and
	\(T^\ast G\), the morphism \(\mu_\cN\) is identified
	at the generic point with the moment map
	\(\mu(u,x)=(\Ad_u(x),x)\).
	Set \(U=\varrho(u)\), \(B=d\varrho(x)\) and
	\(A=d\varrho(\Ad_u(x))\).
	Then \(A=UBU^{-1}\).
	By compatibility of Maurer--Cartan forms with
	homomorphisms of algebraic groups, we have
	\(U^{-1}dU=d\varrho(u^{-1}du)\).
	Consequently, by Lemma~\ref{/symp/isotr/T*G}
	and the definition of \(\kappa\), we have
	\(\te=\tr_\cV(BU^{-1}dU)\) and
	\(\om=-d\tr_\cV(BU^{-1}dU)\).
	
	\begin{lem}  \label{/symp/isotr/tech}
		Let \(\cR\) be the local ring at the generic point
		of a prime divisor \(E\) on a smooth complex
		variety \(\cN\), with uniformizer \(t\), fraction
		field \(\F\) and residue field \(\k\).
		Let $A,B \in \operatorname{Mat}_N(\cR)$ and
		$U \in \operatorname{GL}_N(\F)$ satisfy
		$A = UBU^{-1}$. Suppose that the reductions $A_0,B_0$ modulo the
		maximal ideal of $\cR$ have entries in $\C$.
		Put \(\theta = \operatorname{tr}(BU^{-1}dU)
		\in \Omega^1_{\F/\C}\). Then $\te = c_0 \f{dt}{t} + \b$, where $c_0 \in \C$ and $\b \in \Om_{\cR/\C}^1$ satisfies $d(\b|_\k) = 0$, with \(\b|_\k\) denoting the
		image of \(\b\) under the natural homomorphism
		\(\Om_{\cR/\C}^1\to\Om_{\k/\C}^1\). In particular, \(d\te=d\b\) is regular at
		\(\eta_E\), and its image under the natural
		homomorphism \(\Om_{\cR/\C}^2\to\Om_{\k/\C}^2\)
		is zero.
	\end{lem}
	
	Let us derive Lemma \ref{/symp/isotr/van} from Lemma \ref{/symp/isotr/tech}. 
	
	\begin{proof}[Proof of Lemma~\ref{/symp/isotr/van} assuming Lemma~\ref{/symp/isotr/tech}]
		Set \(N=\dim \cV\) and fix a basis of \(\cV\).
		Since \(\mu_\cN=\mu_\cM\circ\rho\colon
		\cN\to\fg\op\fg\) is a regular morphism, its
		components, identified at the generic point
		with \(\Ad_u(x)\) and \(x\), have coordinates
		in \(\cR\). Consequently, \(A=d\varrho(\Ad_u(x))\) and
		\(B=d\varrho(x)\) belong to \(\Mat_N(\cR)\).
		Moreover, since \(\rho(E)=Z\) and
		\(\mu_\cM(Z)=\{\xi\}\), the morphism
		\(\mu_\cN\) is constant on \(E\).
		Hence \(A_0,B_0\in\Mat_N(\C)\).
		Finally, with \(U=\varrho(u)\in\GL_N(\F)\),
		we have \(A=UBU^{-1}\) and
		\(\te=\tr(BU^{-1}dU)\). Thus all the assumptions of
		Lemma~\ref{/symp/isotr/tech} are satisfied,
		and the image of \(d\te\) under the natural
		homomorphism
		\(\Om_{\cR/\C}^2\to\Om_{\k/\C}^2\)
		vanishes.
		Since \(\om_\cN=-d\te\) as rational differential
		forms, the restriction of \(\om_\cN\) to the
		generic point of \(E\) vanishes.
		As \(\om_\cN|_E\) is a regular \(2\)-form on
		the smooth irreducible variety \(E\), it
		vanishes everywhere.
	\end{proof}

	\begin{proof}[Proof of Lemma \ref{/symp/isotr/tech}]
		Let us describe the mechanism of the proof. In the first step we show using Smith normal form that the Liouville form has at most a logarithmic pole along $E$. In the second step, we show using constancy of $(A, B)$ on $E$ that the residue of the logarithmic pole along $E$ is constant. In the last step, we show that the regular part of $\te$ specializes to a closed one-form.
		
		\emph{Step 1}. By the subscript $0$ we denote reduction modulo the maximal ideal, so we get a map $\Mat_N(\cR) \to \Mat_N(\k)$, $C \mapsto C_0$. It follows from the Smith normal form
		theorem that we can write
		\[
		U=P D Q^{-1},\qquad D=\operatorname{diag}(t^{m_1},\ldots,t^{m_N}),
		\]
		where \(P,Q\in\GL_N(\cR)\) and
		\(m_1\mr\ldots\mr m_N\) are integers.
		Set \(A'=P^{-1}AP\) and \(B'=Q^{-1}BQ\). 
		Let $r_1<\ld<r_l$ be the distinct exponents
		occurring in $D$, and use the corresponding
		block decomposition of the matrices $A'$ and $B'$.
		The equality \(A'_{ij}=t^{r_i-r_j}B'_{ij}\)
		holds for the corresponding blocks.
		Since both $A'$ and $B'$ have entries in $\cR$,
		we obtain \(A'_{ij,0}=0\) if \(i > j\), and 
		\(B'_{ij,0}=0\) if $i < j$. Moreover, $A'_{ii}=B'_{ii}$.
		Thus $A'_0$ is block upper triangular and
		$B'_0$ is block lower triangular, with common
		diagonal blocks $K_i$. 
		
		Each such diagonal block $K_i$ has
		characteristic polynomial dividing the characteristic polynomial of \(A_0\), which splits over
		\(\C\). It can therefore be put in upper triangular form over \(\k\). Lift
		each change-of-basis-matrix to an invertible matrix over \(\mathcal R\) by
		lifting its entries. Right-multiplying both
		\(P\) and \(Q\) by the resulting block diagonal matrix preserves \(U\) because
		it commutes with \(D\). After this choice \(P_0^{-1}A_0P_0\) is upper
		triangular, and \(Q_0^{-1}B_0Q_0\) is upper triangular in the order
		that reverses the blocks and preserves the order within each block. We will need this observation later in Step 3.
		
		Now let us compute $\te = \tr(BU^{-1} dU)$. 
		Differentiating $U=PDQ^{-1}$ and using
		$d(Q^{-1})=-Q^{-1}(dQ)Q^{-1}$, we obtain
		\[
		U^{-1}dU
		=
		QD^{-1}P^{-1}(dP)DQ^{-1}
		+QD^{-1}(dD)Q^{-1}
		-(dQ)Q^{-1}.
		\]
		By cyclicity of trace and the identity
		$A=UBU^{-1}$, it follows that
		\[\te
		=\tr(A\,dP\,P^{-1})
		-\tr(B\,dQ\,Q^{-1})
		+\tr(B'D^{-1}dD)\\
		=\tr(A\,dP\,P^{-1})
		-\tr(B\,dQ\,Q^{-1})
		+c\f{dt}{t},\]
		where \(c=\sum_{i=1}^N m_i(B')_{ii}\in\cR\). In particular, 
		\(\te=\t{\b}+c\f{dt}{t},
		\t{\b}\in\Om^1_{\cR/\C}\).

		\emph{Step 2}. By the definition of $c$, its reduction modulo $t$
		is $c_0 = \sum_{j=1}^l r_j\tr K_j$. The characteristic polynomial of each $K_j$
		divides the characteristic polynomial of $A_0$,
		which splits over $\C$. Therefore all the eigenvalues of $K_j$ belong
		to $\C$, and hence $\tr(K_j)\in\C$.
		It follows that $c_0 \in \C$. Thus we can write $c=c_0+ta$, where
		$c_0\in\C$ and $a\in\cR$. We get \(\te=c_0\frac{dt}{t}+\b\), where $\b = \t{\b} + a \, dt \in \Om_{\cR/\C}^1$, $c_0 \in \C$.
		
		\emph{Step 3}. It remains to prove that $\t{\b}$ and $a \, dt$ specialize to a closed form on $E$, that is, $(d\t{\b} + d(a \, dt)) |_\k = 0$. Note that $d(a \, dt) = da \w dt$, and this clearly specializes to a zero form on $E = \{t = 0\}$. It remains to prove that $\t{\beta}|_\k=\tr(A_0\,dP_0\,P_0^{-1})-\tr(B_0\,dQ_0\,Q_0^{-1})$ is closed. More generally, let \(C_0\in\Mat_N(\C)\) and \(V_0\in\GL_N(\k)\),
		and suppose \(V_0^{-1}C_0 V_0\) is upper triangular in some ordering of the basis.
		We claim that then the 1-form $\tr(C_0 \, dV_0 \, V_0^{-1}) \in \Om_{\k/\C}^1$ is closed.
		Then we apply this claim to \((A_0,P_0)\) and
		\((B_0,Q_0)\), obtain \(d(\t{\beta}|_\k)=0\).
		
		Now let us prove the claim. Since $C_0$ has entries in $\C$, there exists $S \in \GL_N(\C)$
		such that $S^{-1}C_0S$ is upper triangular. Also there exists a permutation matrix $T \in \GL_N(\C)$
		such that $T^{-1} V_0^{-1}C_0 V_0 T$ is upper triangular in the standard ordering of the basis.
		Set $\t{C}_0 = S^{-1} C_0 S$, $\t{V}_0 = S^{-1} V_0 T$. Then $\t{V}_0^{-1} \t{C}_0 \t{V}_0 = 
		T^{-1} V_0^{-1} C_0 V_0 T$. Hence both $\t{C}_0$ and $\t{V}_0^{-1} \t{C}_0 \t{V}_0$ are upper triangular. 
		We also have $\tr(\t{C}_0 d\t{V}_0 \t{V}_0^{-1}) = \tr(S^{-1}C_0 dV_0 V_0^{-1} S) = \tr(C_0 dV_0 V_0^{-1})$. Here we used that $T, S$ are constant matrices, hence $d\t{V}_0 = S^{-1} dV_0 T$. Without loss of generality we assume that $C_0$ and \(V_0^{-1}C_0 V_0\) are upper triangular.
		
		The Bruhat decomposition says that \(V_0=b_1 w b_2\), with \(b_1,b_2\) invertible
		upper triangular and \(w\) a permutation matrix. As \(dw=0\), \(\tr(C_0\,dV_0\,V_0^{-1}) = \tr(C_0 db_1 w b_2 b_2^{-1} w^{-1} b_1^{-1}) + \tr(C_0 b_1 w \, db_2 b_2^{-1} w^{-1} b_1^{-1}) =
		\tr(C_0\,db_1\,b_1^{-1})+\tr((V_0^{-1}C_0V_0)b_2^{-1}db_2)\).
		In a product of upper triangular matrices, the
		diagonal entries multiply entry by entry.
		The diagonal entries of \(C_0\) and
		\(V_0^{-1}C_0V_0\) are eigenvalues of \(C_0\),
		and hence belong to \(\C\).
		Each trace is thus a linear combination over \(\C\)
		of logarithmic differentials \(\f{da}{a}\),
		where \(a\in\k^\times\) runs through the diagonal
		entries of \(b_1\) and \(b_2\).
		Consequently, both traces are closed.
		This proves the claim and hence the lemma.
	\end{proof}
	
	
	\subsection{Proof of Theorem \ref{/intr/theo:ss}} \label{/symp/pf/}
	
	We retain the notation of \S\ref{/symp/isotr/}.
	Set \(H=G\times G\), \(\fh=\fg\oplus\fg\) and
	\(\mu=\mu_\cM\). We need to show that
	\(2\dim Z^\circ+\dim\O_\xi\mr\dim\cM\),
	where \(\O_\xi\) is the coadjoint \(H\)-orbit
	through \(\xi\in\fh^\ast\). Fix a point \(m\in Z^\circ\) and set
	\(W=T_m Z^\circ\) and \(V=T_m S'\).
	By Proposition~\ref{/symp/isotr/main}, \(W\) is
	an isotropic subspace of the symplectic space \(V\).
	The idea is to construct a symplectic subspace
	\(J_0\sb V\) of dimension \(\dim\O_\xi\) such that
	\(W\sb J_0^\bot\).
	
	Let \(J=T_m(H\cdot m)\) be the tangent space to
	the \(H\)-orbit through \(m\).
	Since the \(H\)-action on \(\cM\) is Hamiltonian,
	the vector fields of the infinitesimal \(H\)-action
	are Hamiltonian and hence tangent to the symplectic
	leaves. In particular, \(J\sb V\). 
	For \(x\in\fh\), denote by \(\vte_x\) the
	corresponding Hamiltonian vector field on \(\cM\)
	and by \(H_x=\<\mu,x\>\) the corresponding
	Hamiltonian function. The Poisson structure on $S'$ is the restriction
	of the Poisson structure on $\cM$. Consequently,
	the restriction of the Hamiltonian vector field
	associated with $H_x$ is the Hamiltonian
	vector field on $S'$ associated with $H_x|_{S'}$.
	Thus, by the definition of the moment map, for any
	\(v\in V\) we have \(\om_{S',m}(\vte_x(m),v)
	=d_m H_x(v)=\<d_m\mu(v),x\>\).
	Since \(\mu|_{Z^\circ}=\xi\) is constant, we have
	\(d_m\mu|_W=0\).
	Consequently, \(\om_{S',m}(\vte_x(m),w)=0\)
	for every \(x\in\fh\) and \(w\in W\), so
	\(W\sb J^\bot\).
	
	Let us show that
	\(\rk(\om_{S',m}|_J)=\dim\O_\xi\).
	Consider the skew-symmetric bilinear form
	\(\om_\fh\) on \(\fh\) given by
	\(\om_\fh(x,y)=\om_{S',m}(\vte_x(m),\vte_y(m))\).
	We claim that \(\om_\fh(x,y)=\<\xi,[x,y]\>\).
	Indeed, by equivariance of the moment map (see \cite[Lemma 1.4.2]{cg97}),
	we have \(d_m\mu(\vte_y(m))=\ad_y^\ast(\xi)\).
	Consequently, \(\om_\fh(x,y)
	=d_m H_x(\vte_y(m)) = \<d_m\mu(\vte_y(m)), x\>
	=\<\ad_y^\ast(\xi),x\>
	=\<\xi,[x,y]\>\).
	It follows that \(\rad\om_\fh=Z_\fh(\xi)\), where
	\(Z_\fh(\xi)\) denotes the stabilizer of \(\xi\)
	under the infinitesimal coadjoint action.
	Hence
	\(\rk\om_\fh=\dim\fh-\dim Z_\fh(\xi)=\dim\O_\xi\).
	Since \(\om_\fh\) is the pull-back of
	\(\om_{S',m}|_J\) along the surjective linear map
	\(\fh\to J\), \(x\mapsto\vte_x(m)\), we obtain
	\(\rk(\om_{S',m}|_J)=\rk\om_\fh=\dim\O_\xi\).
	
	Choose a linear complement \(J_0\) to the radical
	of \(\om_{S',m}|_J\), so that
	\(J=J_0\oplus\rad(\om_{S',m}|_J)\).
	The restriction of \(\om_{S',m}\) to \(J_0\)
	is non-degenerate, and
	\(\dim J_0=\rk(\om_{S',m}|_J)=\dim\O_\xi\).
	Since \(J_0\sb J\), we have
	\(W\sb J^\bot\sb J_0^\bot\).
	Moreover, \(J_0^\bot\) is a symplectic subspace
	of \(V\) of dimension \(\dim V-\dim\O_\xi\).
	Since \(W\) is isotropic, we obtain
	\[
	2\dim W\mr\dim J_0^\bot
	=\dim V-\dim\O_\xi.
	\]
	Thus
	\[
	2\dim Z+\dim\O_\xi
	=2\dim W+\dim\O_\xi
	\mr\dim S'\mr\dim\cM,
	\]
	where we use that \(Z^\circ\) is a dense open
	subset of \(Z\).
	
	Taking the maximum over all irreducible components
	\(Z\) of \(\mu^{-1}(\xi)_\red\), we conclude that
	\(2\dim\mu^{-1}(\xi)+\dim\O_\xi\mr\dim\cM\).
	This completes the proof of
	Theorem~\ref{/intr/theo:ss}.

	\newcommand{\Addresses}{{
			\bigskip
			
			\textsc{National Research University Higher School of Economics, Russian Federation, Department of
				Mathematics, 6 Usacheva st, 119048 Moscow}\par\nopagebreak
			\textit{E-mail address}, Nikolay Kononenko: \: \texttt{nakononenko@edu.hse.ru}
			
	}}
	
	\Addresses

\end{document}